\documentclass[12pt, reqno, a4paper]{amsart}
\usepackage[all]{xy}

\usepackage{ amssymb, amsmath, enumerate, amsfonts, amsthm, mathrsfs, url, bm, mathtools, comment}

\numberwithin{equation}{section}

\usepackage{xcolor}  	
\usepackage[backref=page]{hyperref}
\hypersetup{
	colorlinks,
	linkcolor={blue!60!black},
	citecolor={blue!60!black},
	urlcolor={red!60!black}
}

\usepackage{color}

\usepackage[margin=1.25in]{geometry}

\RequirePackage{doi}

\usepackage[square,sort,comma,numbers]{natbib}
\makeatletter
\@namedef{subjclassname@2020}{%
	\textup{2020} Mathematics Subject Classification}
\makeatother

\newtheorem{theorem}{Theorem}[section]
\newtheorem{question}[theorem]{Question}

\newtheorem{corollary}[theorem]{Corollary}

\newtheorem{proposition}[theorem]{Proposition}
\newtheorem{lemma}[theorem]{Lemma}
\newtheorem{example}[theorem]{Example}

\theoremstyle{definition}
\newtheorem{definition}[theorem]{Definition}
\newtheorem*{remark}{Remark}
\newtheorem*{theorem*}{Theorem}
\newtheorem*{corollary*}{Corollary}

\numberwithin{theorem}{section}

\author{Mayara Antunes}
\address{Universidade Federal Fluminense, RJ, Brasil.}
\email{mayaraantunes@id.uff.br}

\author{Alexander Arbieto}
\address{Instituto de Matemática, Universidade Federal do Rio de Janeiro, RJ, Brasil}
\email{arbieto@im.ufrj.br}

\author{Manuel Saavedra}
\address{Departamento de Matematica, Universidade Estadual Paulista, Sao José
	do Rio Preto, SP, Brasil}
\email{manuel.saavmath@gmail.com}

\thanks{}

\begin{document}

\title[Disjoint systems and uniformly positive entropy]
{Disjoint systems and uniformly positive entropy in fuzzy hyperspaces}

\begin{abstract}
	We study the dynamics of continuous self-maps of $X$ through
	their hyperextensions on the hyperspace $\mathcal{K}(X)$ of
	nonempty compact subsets of $X$ and their Zadeh extensions
	on the space $\mathcal{F}(X)$ of normal upper semicontinuous
	fuzzy sets with compact support. We extend the notion of
	uniformly positive entropy of order $n$ to general metric
	spaces by requiring a common compact set of initial points
	from which every itinerary through prescribed neighborhoods
	can be realized along a set of times of positive density.
	For $n\geq 2$ and $X$ with at least $n$ points, we prove the
	equivalence of this property for the base map, its
	hyperextension, and its Zadeh extension under either the
	supremum or the Skorokhod metric. This extends Huang and Ye's
	result for the hyperspace of a compact metric space.
	
	For tuples of maps, we consider disjoint transitivity and
	disjoint topological recurrence relative to Furstenberg
	families. Requiring either property on all finite Cartesian
	powers gives equivalent conditions for the original tuple,
	its hyperextensions, and its Zadeh extensions with either
	metric. When the maps commute pairwise, disjoint topological
	recurrence on $\mathcal{K}(X)$ already implies the
	corresponding recurrence on all these powers. These
	recurrence results extend work of \'Alvarez,
	L\'opez-Mart\'inez and Peris to the disjoint setting. Finally, for a tuple of continuous linear operators on a locally convex Hausdorff space $X$ and a proper filter $\mathcal A$, we show
that disjoint $\mathcal A$-transitivity is equivalent for the induced
actions on $X$, on $\mathcal K(X)$, and on the hyperspace
$\mathcal C(X)$ of nonempty compact convex sets. The same equivalence
holds for disjoint $\mathcal A$-topological recurrence.
\end{abstract}
\maketitle


\section{Introduction}

A central question in dynamical systems is to understand the
asymptotic behavior of most orbits of a system. Depending on the
context, ``most'' may be understood in a topological,
measure-theoretic or statistical sense. A complementary viewpoint
is provided by \emph{collective dynamics}, which studies the
evolution of families of orbits. Different ways of representing
such a family lead to different induced dynamical systems.

A classical example is the action on the hyperspace $\mathcal{K}(X)$
of nonempty compact subsets of the phase space $X$. A continuous
self-map $f$ of $X$ induces the \emph{hyperextension} $\overline f$
by sending each compact set $K$ to its image $f(K)$. When $X$ is
metric, $\mathcal{K}(X)$ is endowed with the Hausdorff metric,
which induces the Vietoris topology. The latter also defines a
topology on $\mathcal{K}(X)$ for general topological spaces
\cite{IN99,SN10}. Much of the work on hyperspace dynamics
concerns the transfer of properties between $f$ and $\overline f$,
including transitivity \cite{acosta2009transitivity}, recurrence
\cite{alvarez2025recurrence} and shadowing
\cite{good2016shadowing,arbieto2023shadowing}. For a survey of
collective dynamics, see \cite{ML12}.

Another induced system arises from the push-forward action on
Borel probability measures \cite{bauer1975topological}. On a
compact metric space, a map of zero topological entropy can induce
infinite topological entropy on the hyperspace of compact sets
\cite{kwietniak2007topological}. For the push-forward action,
Glasner and Weiss proved that zero topological entropy is preserved
\cite{GW95}. The choice of hyperspace also matters for set-valued
dynamics. One can, for instance, restrict the induced action to
subcontinua \cite{CIM02,arbieto2023shadowing} or, in the linear
setting, to compact convex sets \cite{BPR17}.

Our main interest is in Zadeh's extension, which describes the
evolution of fuzzy sets. A fuzzy set is represented by a function
$u\colon X\to[0,1]$ that assigns to each point a degree of membership
\cite{Z65}. This generalises characteristic functions by allowing
intermediate membership values. In a greyscale image, for example,
the value assigned to each pixel can represent its grey level.
This is one of several uses of fuzzy sets in image processing
and related applications \cite{KSY97,B15}.

We work with the space $\mathcal{F}(X)$ of normal upper semicontinuous
fuzzy sets with compact support. The Zadeh extension $\hat f$ assigns
to each point the supremum of the membership values over its
preimages under $f$, with value zero when there are none. At each
positive level $\alpha$, the $\alpha$-cut of $\hat f(u)$, the set
where its membership values are at least $\alpha$, is the image
under $f$ of the corresponding cut of $u$ \cite{jardon2020some}.
This relation connects the dynamics of fuzzy sets and compact
sets and underlies comparisons of transitivity, recurrence and
chaotic behaviour \cite{RC08,jardon2020transitivity,alvarez2025recurrence,ALar}.
We write $\mathcal{F}_\infty(X)$ and $\mathcal{F}_0(X)$ for this
space endowed with the supremum and Skorokhod metrics, respectively.
For the dynamics associated with the endograph metric, see the work
of L\'opez-Mart\'inez \cite{Lar1,Lar2}.

These comparisons lead us to ask how the dynamics of several maps
acting on the same space are related to those of their extensions.
Furstenberg introduced the notion of disjointness in terms of
joinings \cite{furstenberg1967disjointness}, and Li, Yan and Ye studied
its behaviour under passage to hyperspaces and spaces of measures
\cite{li2015recurrence}. Our starting point is \emph{disjoint
	hypercyclicity}, introduced independently by Bernal-Gonz\'alez and
by B\`es and Peris
\cite{bernalgonzalez2007disjoint,besperis2007disjointness}.
One asks for a common initial vector whose iterates under the
different operators can approximate arbitrary tuples of targets
at common times.

For continuous maps $f_1,\ldots,f_N$ on $X$, the corresponding
open-set condition asks, given nonempty open sets $U_0,\ldots,U_N$,
for $x\in U_0$ and $n\geq 1$ such that $f_i^n(x)\in U_i$ for
every $i$. Cobollo and Peris introduced disjoint
$\mathcal{A}$-transitivity by requiring the set of such times
to belong to a given Furstenberg family $\mathcal{A}$
\cite{cobollo2025disjoint}. Taking the same open set for the
starting point and all its images gives the corresponding notion
of disjoint $\mathcal{A}$-topological recurrence. Sadouk, Benchiheb
and Amouch studied disjoint topological recurrence for operators
on Fr\'echet spaces and characterized it for powers of weighted
shifts \cite{sadouk2025disjoint}.

Even for a single map, the passage to the hyperspace can involve
simultaneous conditions. Banks showed that transitivity of the
hyperextension is equivalent to weak mixing of the base map
\cite{banks2005chaos}.
For recurrence, \'Alvarez, L\'opez-Mart\'inez and Peris showed that
topological $\mathcal{A}$-recurrence on every finite Cartesian power
of the base space is equivalent to the corresponding recurrence of
the hyperextension and of the Zadeh extension with either fuzzy
metric \cite[Corollary~4.2]{alvarez2025recurrence}.

Finite Cartesian powers provide a way to handle the simultaneous
conditions that arise in the induced spaces. A Vietoris neighborhood
can require a compact set to meet several open sets. A finite set
can be chosen to meet these requirements by making the corresponding
pointwise transitions at a common time. The same idea applies to
the finitely many cuts used to approximate a fuzzy set.

For a proper Furstenberg family $\mathcal{A}$, we prove that
the original tuple is disjoint $\mathcal{A}$-transitive on every
finite Cartesian power of $X$ if and only if the same holds for
its hyperextensions, or equivalently for its Zadeh extensions
with either metric
(Theorems~\ref{disjoint-1} and~\ref{fuzzy-disjoint-transitivity}).
The corresponding equivalence for disjoint
$\mathcal{A}$-topological recurrence holds for any Furstenberg
family (Theorems~\ref{prod-d} and~\ref{fuzzy-disjoint-recurrence}).
For pairwise commuting maps, disjoint recurrence on either hyperspace
already gives disjoint recurrence on every finite Cartesian power of
the base space. The recurrence comparison also extends to targets
prescribed by homeomorphisms, provided that all the maps involved
commute pairwise. 

For tuples of continuous linear operators on a locally convex
Hausdorff space $X$, we also compare the dynamics on $\mathcal K(X)$
with the restriction to $\mathcal C(X)$. When $\mathcal A$ is a
proper filter, finite intersections of return-time or hitting-time
sets provide the common times needed to pass to finite Cartesian
powers. Together with the convex hull map on finite sets, this yields
the equivalence of disjoint $\mathcal A$-transitivity on $X$,
$\mathcal K(X)$ and $\mathcal C(X)$ (Theorem \ref{disjoint-transitive}), as well as the
corresponding equivalence for disjoint $\mathcal A$-topological
recurrence (Theorem \ref{topologically-recurrent}).

A second question concerns the freedom to prescribe visits at
many times for the iterates of a single map. We address it through
\emph{uniformly positive entropy} (UPE), introduced by Blanchard as
a topological analogue of the Kolmogorov property \cite{blanchard1992fully}. On
a compact space, UPE requires positive entropy relative to each
open cover consisting of two non-dense sets. Blanchard proved
that UPE implies weak mixing \cite{blanchard1992fully}. Glasner and Weiss showed
that UPE follows from the existence of an invariant probability
measure of full support for which the system has the Kolmogorov
property \cite{GW94}. Huang and Ye extended the notion to order
$n$ and characterised it in terms of itineraries through
neighborhoods of $n$ distinct points along a set of times of
positive density \cite{huang2006local}.

The fuzzy hyperspaces can be noncompact even when the base space
is compact. Several definitions of topological entropy are available
on noncompact spaces
\cite{bowen1973topological,hofer1975topological,canovas2005topological}.
For a comparison of some of these approaches, see
\cite{hasselblatt2008entropy}. For topological entropy of Zadeh
extensions, see
\cite{canovas2017fuzzy,kim2017dynamics}.
The itinerary characterization of Huang and Ye motivates our
definition of $n$-UPE for general metric spaces. For each choice
of target neighborhoods, we require a set of times of positive
density and a common compact set of initial points from which
every itinerary along those times can be realized. By choosing two target neighborhoods at positive distance from each
other, we obtain exponentially many distinguishable orbit segments
starting in the same compact set (Proposition \ref{UPE-Bowen}). Requiring this
compact set to be forward invariant would exclude the locally compact
system in Example \ref{exUPE}, which has $n$-UPE for every $n\geq 2$ but admits
no nonempty compact forward-invariant subset. Its Cánovas--Rodríguez
entropy is therefore zero.

Huang and Ye proved the UPE equivalence between a compact system
and its hyperextension \cite{huang2006local}. Bernardes, Darji and
Vermersch obtained the corresponding result for the push-forward on
  probability measures \cite{bernardes2022upe}.

We extend the hyperspace result of Huang and Ye to continuous self-maps
$f\colon X\to X$ of possibly noncompact metric spaces. For each $n\geq 2$
with $|X|\geq n$, we show that $f$ has $n$-UPE if and only if its
hyperextension on $\mathcal K(X)$ does. The same equivalence holds for
the Zadeh extension of $f$ on $\mathcal F(X)$ endowed with either the
supremum or the Skorokhod metric (Theorem \ref{t.upe}).

Section~2 recalls the hyperspace constructions and the relevant
notions of entropy, and introduces $n$-UPE for general metric
spaces. Section~3 treats disjoint transitivity and disjoint
topological recurrence on the hyperspaces of compact sets, fuzzy
sets and compact convex sets. Section~4 proves the equivalence
for $n$-UPE.

\section{Background and Notation}

In this section, we recall and present some basic properties of the maps induced on $\mathcal{K}(X)$ and $\mathcal{F}(X)$ and introduce a notion of uniformly positive entropy for arbitrary metric spaces motivated by the characterization of Huang and Ye.

\subsection{The hyperspace $\mathcal{K}(X)$ and the hyperextension map}

Let $X$ be a topological space. The hyperspace of all nonempty compact subsets of $X$ is denoted by
\[
\mathcal{K}(X)
:=
\{K\subseteq X : K \text{ is compact and nonempty}\}.
\]
We endow $\mathcal{K}(X)$ with the \emph{Vietoris topology}. To recall its definition, let $n\geq 1$ and let $U_1,\ldots,U_n$ be nonempty open subsets of $X$. Set
\[
\mathcal{V}(U_1,\ldots,U_n)
:=
\left\{
A\in\mathcal{K}(X) :
A\subseteq \bigcup_{j=1}^n U_j
\ \text{and}\
A\cap U_j\neq\emptyset
\text{ for every } 1\leq j\leq n
\right\}.
\]
These sets form a basis for the Vietoris topology.

When the topology of $X$ is induced by a metric $d$, the Vietoris topology on $\mathcal{K}(X)$ is induced by the associated \emph{Hausdorff metric}, defined by
\[
d_H(A,C)
:=
\inf\left\{
\varepsilon>0 :
A\subseteq B(C,\varepsilon)
\ \text{and}\
C\subseteq B(A,\varepsilon)
\right\},
\]
where
$B(A,\varepsilon):=\{x\in X : d(x,A)<\varepsilon\}$
denotes the $\varepsilon$-neighbourhood of $A$.

Since continuous maps preserve compactness, a continuous map on $X$ naturally induces a map on $\mathcal{K}(X)$. This leads to the following definition.

\begin{definition}
Let $f\colon X\to X$ be a continuous map. The \emph{hyperextension} of $f$ is the map
\[
\overline{f}\colon \mathcal{K}(X)\to\mathcal{K}(X)
\]
defined by
\[
\overline{f}(K):=f(K),
\qquad K\in\mathcal{K}(X),
\]
where $f(K):=\{f(x):x\in K\}$.
\end{definition}

The hyperextension $\overline{f}$ is continuous with respect to the Vietoris topology.

Suppose now that $X$ is a locally convex Hausdorff space. Its linear structure allows us to consider the hyperspace of nonempty compact convex subsets,
\[
\mathcal{C}(X)
:=
\{C\in\mathcal{K}(X) : C \text{ is convex}\},
\]
endowed with the topology inherited from $\mathcal{K}(X)$.

Let $T\colon X\to X$ be a continuous linear operator. By linearity, $T$ preserves convexity, while continuity ensures that it preserves compactness. Thus $\mathcal{C}(X)$ is invariant under $\overline{T}$, and we denote the corresponding restriction by
\[
\widetilde{T}
:=
\overline{T}\big|_{\mathcal{C}(X)}
\colon \mathcal{C}(X)\to\mathcal{C}(X).
\]

We will also use the family of nonempty finite subsets of $X$,
\[
\mathbb{F}(X)
:=
\{F\subseteq X : F \text{ is finite and nonempty}\},
\]
which is regarded as a subspace of $\mathcal{K}(X)$.

Taking convex hulls provides a natural connection between the dynamics on these spaces. For a subset $K$ of $X$, let $\mathrm{co}(K)$ denote its convex hull, that is, the set of all convex combinations of elements of $K$, and let $\overline{\mathrm{co}}(K)$ denote its closure in $X$. The following lemma describes this connection.

\begin{lemma}[\cite{BPR17}]\label{semi-conju}
Let $T$ be a continuous linear operator on a locally convex Hausdorff space $X$. The map
\[
S_0\colon \mathbb{F}(X)\to\mathcal{C}(X),
\qquad
S_0(F):=\mathrm{co}(F),
\]
is continuous, has dense range, and satisfies
\[
S_0\circ
\left(\overline{T}\big|_{\mathbb{F}(X)}\right)
=
\widetilde{T}\circ S_0.
\]
If, in addition, $X$ is complete, then $S_0$ extends to the continuous surjection
\[
S\colon \mathcal{K}(X)\to\mathcal{C}(X),
\qquad
S(K):=\overline{\mathrm{co}}(K),
\]
which satisfies
\[
S\circ\overline{T}
=
\widetilde{T}\circ S.
\]
\end{lemma}

\subsection{The hyperspace $\mathcal{F}(X)$ and Zadeh's extension}

Let $(X,d)$ be a metric space. The connection between fuzzy sets and
the hyperspace $\mathcal{K}(X)$ comes from considering, at each level,
the points whose degree of membership reaches that level.

\begin{definition}
A \emph{fuzzy set} on $X$ is a function $u\colon X\to[0,1]$, where
$u(x)$ denotes the degree of membership of $x$. It is \emph{normal}
if $u(x)=1$ for some $x\in X$, and \emph{upper semicontinuous} if
$\{x\in X:u(x)\geq c\}$ is closed for every $c\in[0,1]$.
\end{definition}

For $\alpha\in(0,1]$, the \emph{$\alpha$-cut} of $u$ is
\[
u_\alpha:=\{x\in X:u(x)\geq\alpha\}.
\]
At level zero, we take the closure of the set of points with
positive membership. Thus the \emph{$0$-cut} is the support of $u$,
\[
u_0:=\operatorname{supp}(u)
=\overline{\bigcup_{\alpha\in(0,1]}u_\alpha}
=\overline{\{x\in X:u(x)>0\}}.
\]
We denote by $\mathcal{F}(X)$ the family of normal, upper
semicontinuous fuzzy sets with compact support. These conditions
ensure that $u_\alpha\in\mathcal{K}(X)$ for every
$u\in\mathcal{F}(X)$ and every $\alpha\in[0,1]$.

\begin{remark}
We also write $[u]_\alpha$ for $u_\alpha$ when brackets help
distinguish the level from other indices, as in $[u_j]_\alpha$.
\end{remark}

The \emph{supremum metric} compares cuts at the same level. It is
defined on $\mathcal{F}(X)$ by
\[
d_\infty(u,v)
:=\sup_{\alpha\in[0,1]}d_H(u_\alpha,v_\alpha),
\qquad u,v\in\mathcal{F}(X),
\]
where $d_H$ is the Hausdorff metric on $\mathcal{K}(X)$.

The \emph{Skorokhod metric} allows a small reparametrisation of
the membership levels before the cuts are compared. This
construction goes back to Joo and Kim \cite{joo2000skorokhod}
for fuzzy numbers. Let $\mathcal{H}$ be the family of strictly
increasing homeomorphisms of $[0,1]$ onto itself. For
$u,v\in\mathcal{F}(X)$, set
\[
d_0(u,v)
:=\inf_{\xi\in\mathcal{H}}
\max\left\{
\sup_{\alpha\in[0,1]}|\xi(\alpha)-\alpha|,
\ d_\infty(u,\xi\circ v)
\right\}.
\]
We write $\mathcal{F}_\infty(X):=(\mathcal{F}(X),d_\infty)$ and
$\mathcal{F}_0(X):=(\mathcal{F}(X),d_0)$, and denote the corresponding
open balls by $B_\infty(u,\varepsilon)$ and $B_0(u,\varepsilon)$.

Taking $\xi=\operatorname{id}_{[0,1]}$ gives
\[
d_0(u,v)\leq d_\infty(u,v),
\qquad u,v\in\mathcal{F}(X).
\]
Thus every $d_0$-open set is $d_\infty$-open. The space
$\mathcal{F}_0(X)$ is separable if and only if $X$ is separable
\cite[Theorem~4.12]{jardon2020some}. The space
$\mathcal{F}_\infty(X)$ is nonseparable whenever $X$ has at least
two points \cite[Section~5]{alvarez2025recurrence}.

Every $K\in\mathcal{K}(X)$ can be viewed as a fuzzy set through
its characteristic function
\[
\chi_K(x)=
\begin{cases}
1, & x\in K,\\
0, & x\notin K.
\end{cases}
\]
All the cuts of $\chi_K$, including its $0$-cut, equal $K$.
The two metrics give the same distance from $\chi_K$ to any
fuzzy set \cite[Proposition~4.3]{jardon2020some}.

\begin{proposition}\label{igualdademetricas}
For every $u\in\mathcal{F}(X)$ and every $K\in\mathcal{K}(X)$,
\[
d_0(u,\chi_K)=d_\infty(u,\chi_K).
\]
\end{proposition}

\begin{proof}
Every $\xi\in\mathcal{H}$ fixes $0$ and $1$, so
$\xi\circ\chi_K=\chi_K$. The second term in the maximum defining
$d_0(u,\chi_K)$ is therefore independent of $\xi$. Taking
$\xi=\operatorname{id}_{[0,1]}$ gives the equality.
\end{proof}

In particular, $K\mapsto\chi_K$ embeds $(\mathcal{K}(X),d_H)$
isometrically into both $\mathcal{F}_\infty(X)$ and
$\mathcal{F}_0(X)$.

Although $d_\infty$ involves all membership levels, the cuts of
a finite family of fuzzy sets can be approximated using a common
finite partition of $[0,1]$. For the corresponding statement
for a single fuzzy set, see \cite[Lemma~2.6]{alvarez2025recurrence}.

\begin{lemma}\label{parti}
Let $u_1,\ldots,u_k\in\mathcal{F}(X)$ and let $\varepsilon>0$.
There exists a partition
\[
0=\alpha_0<\alpha_1<\cdots<\alpha_N=1
\]
such that
\[
d_H\bigl([u_j]_\alpha,[u_j]_{\alpha_{i+1}}\bigr)<\varepsilon
\]
for every $1\leq j\leq k$, every $0\leq i<N$ and every
$\alpha\in(\alpha_i,\alpha_{i+1}]$. The first interval may also
include zero. In particular,
$d_H([u_j]_0,[u_j]_{\alpha_1})<\varepsilon$ for every $j$.
\end{lemma}

\begin{proof}
The set $M:=\bigcup_{j=1}^{k}[u_j]_0$ is compact. Cover $M$ by
finitely many closed balls $C_1,\ldots,C_r$ of radius
$\varepsilon/3$ in $M$. For each $j$ and $\ell$, let
$b_{j,\ell}:=\max_{x\in C_\ell}u_j(x)$. These maxima exist by
upper semicontinuity. The partition consists of $0$, $1$ and
the distinct positive values among the $b_{j,\ell}$.

Fix $j$ and $\alpha\in(\alpha_i,\alpha_{i+1}]$. If
$x\in[u_j]_\alpha$, choose $C_\ell$ containing $x$. Then
$b_{j,\ell}\geq u_j(x)\geq\alpha>\alpha_i$. Since $b_{j,\ell}$
is a partition point, it is at least $\alpha_{i+1}$. A point
where this maximum is attained therefore belongs to
$C_\ell\cap[u_j]_{\alpha_{i+1}}$. It follows that
$d(x,[u_j]_{\alpha_{i+1}})\leq 2\varepsilon/3$. Together with
$[u_j]_{\alpha_{i+1}}\subseteq[u_j]_\alpha$, this gives the
required Hausdorff bound.

For the first interval, the same bound holds at zero. Indeed,
every point with positive membership lies within distance
$2\varepsilon/3$ of $[u_j]_{\alpha_1}$. The distance to this
set is continuous, so the bound extends to their closure
$[u_j]_0$. Since $[u_j]_{\alpha_1}\subseteq[u_j]_0$, the
Hausdorff distance is again at most $2\varepsilon/3$.
\end{proof}

A continuous map $f\colon X\to X$ acts on fuzzy sets by
transporting membership values along $f$. Its \emph{Zadeh
extension} $\widehat{f}\colon\mathcal{F}(X)\to\mathcal{F}(X)$
is given by
\[
\widehat{f}(u)(x)=
\begin{cases}
\sup\{u(y):f(y)=x\}, & x\in f(X),\\
0, & x\notin f(X).
\end{cases}
\]
For $u\in\mathcal{F}(X)$, the fuzzy set $\widehat{f}(u)$ is again
normal, upper semicontinuous and compactly supported
\cite[Proposition~1.17]{oliveira2018fuzzy}. The map $\widehat{f}$
is continuous with respect to both $d_\infty$ and $d_0$
\cite[Theorems~4.7 and~4.8]{jardon2020some}.

The action of $\widehat{f}$ on each cut is given by the
ordinary image under $f$ \cite[Proposition~3.1]{jardon2020some}.
This identity connects Zadeh's extension to the hyperextension
$\overline{f}$ and determines how the cuts evolve under iteration.

\begin{proposition}\label{propiedades}
Let $f\colon X\to X$ be continuous. For $u\in\mathcal{F}(X)$,
$\alpha\in[0,1]$, $n\in\mathbb{N}\cup\{0\}$ and
$K\in\mathcal{K}(X)$, the following hold.
\begin{enumerate}
    \item[(a)] $[\widehat{f}(u)]_\alpha=f([u]_\alpha)$.
    \item[(b)] $(\widehat{f})^n=\widehat{f^n}$.
    \item[(c)] $\widehat{f}(\chi_K)
        =\chi_{\overline{f}(K)}=\chi_{f(K)}$.
    \item[(d)] If $x\in[u]_\alpha$, then
        $f^n(x)\in\bigl[(\widehat{f})^n(u)\bigr]_\alpha$.
\end{enumerate}
\end{proposition}

\begin{proof}
For $0<\alpha\leq1$, suppose that
$\widehat{f}(u)(x)\geq\alpha$. Since $u$ vanishes outside its
support, this positive supremum can be taken over the nonempty
compact set $[u]_0\cap f^{-1}(\{x\})$. Upper semicontinuity
ensures that $u$ attains its maximum there, so there is a
$y\in[u]_\alpha$ with $f(y)=x$. Conversely, the presence of
such a $y$ gives $\widehat{f}(u)(x)\geq\alpha$ by definition.
This proves \textup{(a)} at every positive level.

At level zero, $\{\widehat{f}(u)>0\}=f(\{u>0\})$. Continuity
gives $f([u]_0)\subseteq\overline{f(\{u>0\})}$. The reverse
inclusion holds because $f([u]_0)$ is compact, hence closed,
and contains $f(\{u>0\})$. This proves \textup{(a)} also at
$\alpha=0$.

Iterating \textup{(a)} and applying it to $f^n$ gives
\[
\bigl[(\widehat{f})^n(u)\bigr]_\alpha
=f^n([u]_\alpha)
=\bigl[\widehat{f^n}(u)\bigr]_\alpha
\]
for every $n\geq0$ and $\alpha\in[0,1]$. Since the positive
cuts determine a fuzzy set, this proves \textup{(b)}. The
first equality also gives \textup{(d)}. Finally, all the cuts
of $\chi_K$ equal $K$, so \textup{(a)} shows that all the cuts
of $\widehat{f}(\chi_K)$ equal $f(K)$. This is \textup{(c)}.
\end{proof}

Thus the embedding $K\mapsto\chi_K$ identifies the hyperextension
$\overline{f}$ with the restriction of $\widehat{f}$ to the
characteristic functions of compact sets. At the level of
individual points, \textup{(d)} shows that if $u(x)=1$, then
$(\widehat{f})^n(u)(f^n(x))=1$ for every $n\geq0$.

\subsection{Disjoint systems}\label{subsec:disjoint-systems}

The relation between a map and its induced dynamics has been
studied for recurrence \cite{alvarez2025recurrence} and for
various hyperspaces associated with linear operators
\cite{BPR17,wu2012linear}. We now consider several maps acting on
the same space. In this setting, we follow the images of a common
starting point under the different maps at a common time.

We write $\mathbb{N}=\{1,2,\ldots\}$ and let $X^k$ denote the
$k$-fold Cartesian power of $X$ with the product topology. A
\emph{Furstenberg family} is a collection
$\mathcal{A}\subseteq\mathcal{P}(\mathbb{N})$ that is upward
hereditary. Thus, if $A\in\mathcal{A}$ and
$A\subseteq B\subseteq\mathbb{N}$, then $B\in\mathcal{A}$.
It is \emph{proper} if $\mathbb{N}\in\mathcal{A}$ and
$\varnothing\notin\mathcal{A}$. A proper family closed under
finite intersections is called a \emph{filter}
\cite[Section~2]{huang2012family}.

Let $f_1,\ldots,f_N$ be continuous self-maps of a nonempty
topological space $X$, where $N\geq 2$. Given nonempty open sets
$U_0,\ldots,U_N$, a disjoint hit at time $n$ occurs if some
$x\in U_0$ satisfies $f_i^n(x)\in U_i$ for every $i$. Cobollo
and Peris use a Furstenberg family to specify which sets of
such times are admissible \cite[Definition~2.6]{cobollo2025disjoint}.

\begin{definition}
	Let $\mathcal{A}$ be a proper Furstenberg family. The maps
	$f_1,\ldots,f_N$ are \emph{disjoint $\mathcal{A}$-transitive}
	if for every choice of nonempty open sets $U_0,\ldots,U_N$ in $X$,
	\[
	\left\{n\in\mathbb{N}:
	U_0\cap\bigcap_{i=1}^{N} f_i^{-n}(U_i)\ne\varnothing
	\right\}\in\mathcal{A}.
	\]
	The tuple is \emph{disjoint transitive} if this set of times
	is nonempty for every such choice.
\end{definition}

The corresponding orbit property concerns the product map
$f_1\times\cdots\times f_N$ on $X^N$, starting from a diagonal
point $(x,\ldots,x)$
\cite{bernalgonzalez2007disjoint,besperis2007disjointness}.

\begin{definition}
	A point $x\in X$ is \emph{disjoint hypercyclic} for
	$f_1,\ldots,f_N$ if
	\[
	\bigl\{(f_1^n(x),\ldots,f_N^n(x)):n\geq 0\bigr\}
	\]
	is dense in $X^N$. The tuple is \emph{disjoint hypercyclic} if
	it has a disjoint hypercyclic point.
\end{definition}

The Baire category argument for sequences of operators also
applies to continuous self-maps in the following form
\cite[Proposition~2.3]{besperis2007disjointness}.

\begin{theorem}
	Let $X$ be a nonempty Polish space without isolated points, and
	let $f_1,\ldots,f_N$ be continuous self-maps of $X$. Then the tuple
	is disjoint transitive if and only if its disjoint hypercyclic
	points are dense in $X$. In this case, these points form a dense
	$G_\delta$ subset of $X$.
\end{theorem}

The density requirement is essential. Sanders and Shkarin gave
examples of disjoint hypercyclic pairs of operators for which
the disjoint hypercyclic vectors form a nowhere dense set
\cite{sanders2014existence}.

For recurrence, the initial set and all the target sets coincide.
Sadouk, Benchiheb and Amouch studied this condition for
operators on Fr\'echet spaces \cite{sadouk2025disjoint}.

\begin{definition}
	The tuple $f_1,\ldots,f_N$ is \emph{disjoint topologically
		recurrent} if for every nonempty open set $U\subseteq X$ there
	is an $n\in\mathbb{N}$ such that
	\begin{equation}\label{m-disj-rec}
		U\cap\bigcap_{i=1}^{N} f_i^{-n}(U)\ne\varnothing.
	\end{equation}
	Given a Furstenberg family $\mathcal{A}$, the tuple is
	\emph{disjoint $\mathcal{A}$-topologically recurrent}
	if for every nonempty open set $U\subseteq X$,
	\[
	\left\{n\in\mathbb{N}:
	U\cap\bigcap_{i=1}^{N} f_i^{-n}(U)\ne\varnothing
	\right\}\in\mathcal{A}.
	\]
	
	A point $x\in X$ is \emph{disjoint recurrent} for the tuple if
	for every neighbourhood $U$ of $x$ there are infinitely many
	$n\in\mathbb{N}$ such that $f_i^n(x)\in U$ for every $i$.
	Equivalently, $(x,\ldots,x)$ is recurrent for the product map
	$f_1\times\cdots\times f_N$.
\end{definition}

If the tuple is disjoint topologically recurrent, then
for every nonempty open set $U$, condition \eqref{m-disj-rec}
holds for infinitely many $n$. Indeed, fix a time $n$ for which
\eqref{m-disj-rec} holds and set
$V=U\cap\bigcap_{i=1}^{N}f_i^{-n}(U)$. Since $V$ is nonempty
and open, recurrence gives an $m\in\mathbb{N}$ and a point
$x\in V$ such that $f_i^m(x)\in V$ for all $i$. Then $x\in U$
and $f_i^{n+m}(x)\in U$ for all $i$, so $n+m$ is a larger
disjoint return time to $U$. Thus ordinary disjoint topological
recurrence corresponds to the Furstenberg family of all
infinite subsets of $\mathbb{N}$.

To impose several disjoint hitting or return conditions at a
common time, we work with finite Cartesian powers. For a
continuous self-map $f$ of $X$ and $k\geq 1$, the product map
$f^{(k)}\colon X^k\to X^k$ is given by
\[
f^{(k)}(x_1,\ldots,x_k)=(f(x_1),\ldots,f(x_k)).
\]
When $(X,d)$ is a metric space, we endow $X^k$ with the maximum
metric
\[
d_{(k)}\bigl((x_1,\ldots,x_k),(y_1,\ldots,y_k)\bigr)
=\max_{1\leq j\leq k}d(x_j,y_j).
\]
The tuple $f_1,\ldots,f_N$ is \emph{disjoint weakly mixing of
	order $k$} if $f_1^{(k)},\ldots,f_N^{(k)}$ are disjoint
transitive on $X^k$. When $k=2$, the tuple is simply called
\emph{disjoint weakly mixing} \cite[Definition~3.1]{cobollo2025disjoint}.

\subsection{Topological entropy and uniformly positive entropy}

Topological entropy measures how rapidly the number of
distinguishable orbit segments grows with their length. On a compact
metric space, the classical formulations in terms of open covers
and separated sets give the same invariant. Once compactness is
dropped, these approaches can lead to different notions of entropy.
This distinction matters here because the fuzzy hyperspaces considered
above can be noncompact even when the underlying phase space is
compact. The compact case provides a starting point both for
comparing these notions and for extending uniformly positive
entropy to more general spaces.

\subsubsection{Classical entropy on compact spaces}

Let $X$ be a nonempty compact topological space and let
$f\colon X\to X$ be continuous. The definition of Adler, Konheim
and McAndrew uses open covers to distinguish orbit segments.
Given open covers $\mathcal{U}_1,\ldots,\mathcal{U}_k$ of $X$,
their join is the open cover
\[
\mathcal{U}_1\vee\cdots\vee\mathcal{U}_k
:=
\{U_1\cap\cdots\cap U_k : U_i\in\mathcal{U}_i,\ 1\leq i\leq k\}.
\]
For an open cover $\mathcal{U}$ of $X$ and an integer $m\geq1$, set
\[
\mathcal{U}^{m-1}
:=
\mathcal{U}\vee f^{-1}(\mathcal{U})\vee\cdots
\vee f^{-(m-1)}(\mathcal{U}),
\]
where $f^{-j}(\mathcal{U})$ denotes the cover formed by the
preimages of the members of $\mathcal{U}$ under $f^j$.
The \emph{topological entropy of $f$ relative to $\mathcal{U}$}
is
\[
h_{\mathrm{top}}(f,\mathcal{U})
:=
\lim_{m\to\infty}\frac{1}{m}\log N(\mathcal{U}^{m-1}),
\]
where $N(\mathcal{V})$ is the least cardinality of a subcover
of $\mathcal{V}$. Compactness ensures that these cardinalities
are finite, and subadditivity gives the existence of the limit.
The \emph{topological entropy} of $f$ is then defined by
\[
h_{\mathrm{top}}(f)
:=
\sup_{\mathcal{U}} h_{\mathrm{top}}(f,\mathcal{U}),
\]
where the supremum is taken over all open covers of $X$.

When $X$ carries a compatible metric $d$, the same growth can be
measured by tracking the distance between orbit segments. For
$m\geq1$ and $\varepsilon>0$, a set $S\subseteq X$ is
\emph{$(m,\varepsilon)$-separated} for $f$ if, for every pair
of distinct points $x,y\in S$, there is some $0\leq j<m$
such that
\[
d(f^j(x),f^j(y))>\varepsilon.
\]
Let $s_m(\varepsilon)$ denote the largest cardinality of such a
set. The Bowen--Dinaburg formula \cite[\S~2]{bowen1971entropy}
gives
\[
h_B(f)
:=
\lim_{\varepsilon\downarrow0}
\limsup_{m\to\infty}\frac{1}{m}\log s_m(\varepsilon)
=
h_{\mathrm{top}}(f).
\]
The separated-set formulation also makes sense when the initial
points are drawn from a compact subset of a larger phase space.
This observation will be used below in the noncompact setting.

Positive topological entropy may come from the dynamics on just
one part of the phase space, while the behavior elsewhere remains
regular. Uniformly positive entropy expresses a stronger
requirement by asking for positive entropy relative to every
cover of a prescribed form. Blanchard introduced the order-two
notion \cite{blanchard1992fully}, and Huang and Ye developed the
corresponding notions of higher orders \cite{huang2006local}.

\begin{definition}
	Let $f\colon X\to X$ be a continuous map on a compact metric space
	and let $n\geq2$. We say that $f$ has \emph{uniformly positive
		entropy of order $n$}, or \emph{$n$-UPE}, if every open cover
	$\mathcal{U}$ of $X$ by at most $n$ nondense open sets satisfies
	\[
	h_{\mathrm{top}}(f,\mathcal{U})>0.
	\]
	The case $n=2$ is usually called \emph{uniformly positive entropy}.
\end{definition}

The cover condition has an orbit formulation. Given finitely many
neighborhoods, it asks whether an orbit can follow any prescribed
pattern of visits at times drawn from a common set of positive
density. This formulation comes from the characterization of
entropy tuples by independence
\cite{huang2006local,kerr2007independence}, and it will serve as
the basis for our definition on noncompact spaces.

For $\mathcal{A}\subseteq\mathbb{N}=\{1,2,\ldots\}$, its
\emph{density} is
\[
\operatorname{dens}(\mathcal{A})
:=
\lim_{m\to\infty}
\frac{|\mathcal{A}\cap\{1,\ldots,m\}|}{m},
\]
whenever the limit exists.

\begin{theorem}\label{caracterizacaoupe}
	Let $(X,d)$ be a compact metric space, let $f\colon X\to X$ be
	continuous, and let $n\geq2$. Then $f$ has $n$-UPE if and only
	if, for every $\varepsilon>0$ and every choice of points
	$x_1,\ldots,x_n\in X$, there is a set
	$\mathcal{A}\subseteq\mathbb{N}$ of positive density such that
	every itinerary
	\[
	\underline{s}\in\{1,\ldots,n\}^{\mathcal{A}}
	\]
	is realised by a point $x_{\underline{s}}\in X$ with
	\[
	d\bigl(f^a(x_{\underline{s}}),x_{\underline{s}(a)}\bigr)
	<\varepsilon
	\qquad\text{for every }a\in\mathcal{A}.
	\]
\end{theorem}

In the usual independence formulation, the visits are prescribed
on finite subsets of $\mathcal{A}$. Applying that formulation to
balls of radius $\varepsilon/2$ gives, for each itinerary, a family
of closed-ball conditions with the finite intersection property.
Compactness then gives a point realizing the entire itinerary.

The formulation also covers continuous maps for which $f(X)$ is
a proper subset of $X$. In that case, one can choose disjoint
closed neighborhoods $C$ and $D$ with $C\cap f(X)=\varnothing$.
The cover $\{X\setminus C,X\setminus D\}$ has zero entropy because
$f^{-j}(X\setminus C)=X$ for every $j\geq1$. A ball disjoint from
$f(X)$ also rules out the itinerary condition.

The orbit formulation connects uniformly positive entropy with
the induced dynamics on compact sets. Huang and Ye proved that
$f$ has $n$-UPE if and only if its hyperextension $\overline{f}$
has $n$-UPE \cite[Theorem~8.4]{huang2006local}.

\subsubsection{Entropy on noncompact spaces}

For a noncompact phase space, one must specify which extension of
classical topological entropy is being used. The three definitions
below differ in how much of the phase space they observe.
Throughout this part, $(X,d)$ is a nonempty metric space and
$f\colon X\to X$ is continuous.

The first approach measures entropy on compact subsystems. Each
forward invariant compact set carries a restriction of $f$ to
which the classical definition applies.

\begin{definition}[\cite{canovas2005topological}]
	Let
	\[
	\mathcal{K}_f(X)
	:=
	\{K\in\mathcal{K}(X): f(K)\subseteq K\}.
	\]
	The \emph{C\'anovas--Rodr\'iguez entropy} of $f$ is
	\[
	h_{CR}(f)
	:=
	\sup_{K\in\mathcal{K}_f(X)} h_{\mathrm{top}}(f|_K).
	\]
	If $\mathcal{K}_f(X)$ is empty, we set $h_{CR}(f)=0$.
\end{definition}

Bowen's separated-set construction allows the compact set to
serve simply as a set of initial points. The orbit segments are
then followed in the ambient space, even when they leave that
compact set.

\begin{definition}[\cite{bowen1971entropy}]
	For $K\in\mathcal{K}(X)$, let $s_m(\varepsilon,K)$ be the largest
	cardinality of an $(m,\varepsilon)$-separated subset of $K$,
	where separation is measured along the iterates of $f$ in $X$.
	Set
	\[
	h_B(f,K)
	:=
	\lim_{\varepsilon\downarrow0}
	\limsup_{m\to\infty}
	\frac{1}{m}\log s_m(\varepsilon,K).
	\]
	The \emph{Bowen entropy on compact subsets} is
	\[
	h_B(f)
	:=
	\sup_{K\in\mathcal{K}(X)} h_B(f,K).
	\]
\end{definition}

This entropy may depend on the metric $d$. Bowen later introduced
another notion of entropy for subsets using a construction
modeled on Hausdorff dimension \cite{bowen1973topological}.

Hofer's approach returns to open covers of the whole phase space.
For a finite open cover, every iterated join is finite, so the
same formula for relative entropy still applies.

\begin{definition}[\cite{hofer1975topological}]
	The \emph{Hofer entropy} of $f$ is
	\[
	h_H(f)
	:=
	\sup\bigl\{
	h_{\mathrm{top}}(f,\mathcal{U}) :
	\mathcal{U}\text{ is a finite open cover of }X
	\bigr\}.
	\]
\end{definition}

If $X$ is compact, the two suprema over compact sets are attained
at $K=X$, and the supremum over open covers may be taken over
finite covers. Thus all three definitions recover the classical
value $h_{\mathrm{top}}(f)$.

\subsection{Uniformly positive entropy on noncompact spaces}

The itinerary characterization of Huang and Ye in
Theorem~\ref{caracterizacaoupe} suggests an extension of uniformly
positive entropy to arbitrary metric spaces. We ask that all itineraries
along a set of times of positive density can be realized by points in a
common compact subset of the phase space.

\begin{definition}
	Let $(X,d)$ be a metric space, let $f\colon X\to X$ be continuous,
	and let $n\geq 2$. We say that $f$ has \emph{uniformly positive
		entropy of order $n$} ($n$-UPE) if, for every $\epsilon>0$ and
	every choice of pairwise distinct points $x_1,\ldots,x_n\in X$,
	there exist a set $\mathcal{A}\subseteq\mathbb{N}$ of positive
	density and a compact set $K\subseteq X$ such that every itinerary
	$\underline{s}\in\{1,\ldots,n\}^{\mathcal{A}}$ is realized by a
	point $x_{\underline{s}}\in K$ satisfying
	\[
	d\bigl(f^a(x_{\underline{s}}),x_{s(a)}\bigr)<\epsilon
	\qquad\text{for every }a\in\mathcal{A}.
	\]
\end{definition}

When $X$ is compact and contains at least $n$ points, we may take $K=X$ and recover the itinerary
condition of Theorem~\ref{caracterizacaoupe}. On a noncompact space,
the common compact set gives a fixed set of initial points from
which to count separated orbit segments.

\begin{remark}
	If $X$ contains at least $n$ points and $f$ has $n$-UPE, then $f$
	has $r$-UPE for every $2\leq r\leq n$. Indeed, extend any list
	$x_1,\ldots,x_r$ of distinct points to a list of $n$ distinct
	points and consider only the itineraries with values in
	$\{1,\ldots,r\}$.
\end{remark}

\begin{proposition}\label{UPE-Bowen}
	Let $(X,d)$ be a metric space with at least two points, and let
	$f\colon X\to X$ be continuous. If $f$ has $2$-UPE, then
	$h_B(f)>0$ and $h_H(f)>0$, where $h_B$ is the entropy defined by
	separated sets on compact subsets and $h_H$ is Hofer's entropy.
	Moreover, some compact subset of $X$ has positive Bowen entropy
	in the sense of \cite{bowen1973topological}.
\end{proposition}

\begin{proof}
	Choose distinct points $x_1,x_2\in X$ and take
	$0<\epsilon<d(x_1,x_2)/3$. Write
	\[
	F_i=\{y\in X:d(y,x_i)\leq\epsilon\},
	\qquad i=1,2,
	\]
	and let $0<\delta<d(x_1,x_2)-2\epsilon$. By $2$-UPE, there are
	a compact set $K\subseteq X$ and a set $\mathcal{A}\subseteq\mathbb{N}$
	of density $\rho>0$ that realize all binary itineraries at scale
	$\epsilon$. Set $A_m=\mathcal{A}\cap\{0,\ldots,m-1\}$.
	
	Each word $\sigma\in\{1,2\}^{A_m}$ extends to an itinerary on
	$\mathcal{A}$. Choose a point $y_\sigma\in K$ realizing that
	extension. If $\sigma$ and $\tau$ differ at a time $a\in A_m$,
	then $f^a(y_\sigma)$ and $f^a(y_\tau)$ lie in different sets
	$F_1,F_2$. Their distance is greater than $\delta$. Thus the
	points $y_\sigma$ form an $(m,\delta)$-separated subset of $K$
	of cardinality $2^{|A_m|}$. Since $|A_m|/m\to\rho$, it follows
	that $h_B(f)\geq\rho\log 2$.
	
	The same points give a lower bound for the entropy of the open cover
	$\mathcal{U}=\{X\setminus F_1,X\setminus F_2\}$. Each member of
	\[
	\mathcal{U}_m=\bigvee_{j=0}^{m-1} f^{-j}\mathcal{U}
	\]
	contains at most one point $y_\sigma$. Indeed, at a time when two
	words differ, neither member of $\mathcal{U}$ contains both orbit
	points. Hence $N(\mathcal{U}_m)\geq 2^{|A_m|}$, and consequently
	$h_H(f)\geq\rho\log 2$.
	
	For Bowen's entropy of subsets \cite{bowen1973topological}, the
	same cover can be used with orbit segments of varying lengths.
	Consider the compact set
	\[
	L=K\cap\bigcap_{a\in\mathcal{A}} f^{-a}(F_1\cup F_2).
	\]
	Assign to each point of $L$ its itinerary in $F_1,F_2$ at the
	times in $\mathcal{A}$. Every binary itinerary occurs. If a set
	$E\subseteq X$ is contained in a member of $\mathcal{U}_m$,
	then all points of $E\cap L$ have the same itinerary on $A_m$.
	Their itineraries therefore lie in a cylinder of measure
	$2^{-|A_m|}$ for the fair Bernoulli product measure on
	$\{1,2\}^{\mathcal{A}}$.
	
	Fix $0<t<\rho\log 2$. For any countable cover of $L$ by sets
	$E_j$ contained in members of $\mathcal{U}_{m_j}$, with all
	$m_j$ sufficiently large, the associated cylinders cover
	$\{1,2\}^{\mathcal{A}}$. Consequently,
	\[
	1\leq\sum_j 2^{-|A_{m_j}|}\leq\sum_j e^{-t m_j}.
	\]
	A set contained in a member of $\mathcal{U}_m$ for every $m$
	has at most one itinerary and contributes zero when its length
	is infinite. The estimate gives a uniform lower bound for the
	weighted covering sums at exponent $t$. Thus the Bowen entropy
	of $L$ relative to $\mathcal{U}$ is at least $\rho\log 2$.
\end{proof}

The separated-set argument also yields a lower bound for
$h_{\mathrm{CR}}(f)$ whenever the compact set $K$ in the proof
has compact forward orbit closure. Indeed, in that case
\[
M=\overline{\bigcup_{j\geq 0} f^j(K)}
\]
is compact and forward invariant. The separated sets lie in $M$,
so $h_{\mathrm{top}}(f|_M)\geq\rho\log 2$. The following example
shows that $h_{\mathrm{CR}}(f)$ can vanish on a locally compact
space even when $f$ has UPE of every order.

\begin{example} \label{exUPE}
	Huang, Li, and Ye constructed a nontrivial compact metric
	topological $K$ system $(Y,T)$ in which $T$ is a homeomorphism
	and there is a unique minimal point $p$
	\cite[Example~5.7]{huang2012family}. The point $p$ is fixed.
	Set $X=Y\setminus\{p\}$ and $f=T|_X$. Then $X$ is locally
	compact and $f$ is a homeomorphism of $X$.
	
	Fix $n\geq 2$, $\epsilon>0$, and distinct points
	$x_1,\ldots,x_n\in X$. Choose $0<r<\epsilon$ so that the closed
	balls of radius $r$ about these points in $Y$ avoid $p$. Since
	$(Y,T)$ is topological $K$, Theorem~\ref{caracterizacaoupe}
	provides a set $\mathcal{A}\subseteq\mathbb{N}$ of positive
	density along which every itinerary is realised in $Y$ at
	scale $r$. Let $a_0=\min\mathcal{A}$ and set
	\[
	K=T^{-a_0}\left(
	\bigcup_{i=1}^n \{y\in Y:d(y,x_i)\leq r\}
	\right).
	\]
	This set is compact and avoids $p$, since $T^{a_0}(p)=p$.
	Every point realizing an itinerary at scale $r$ belongs to $K$
	by its visit at time $a_0$. Thus the same points realize the
	itineraries for $f$ at scale $\epsilon$, proving that $f$ has
	$n$-UPE for every $n\geq 2$.
	
	Any nonempty compact forward-invariant subset of $X$ would
	contain a minimal point of $(Y,T)$, which would have to be $p$.
	Hence the family of nonempty compact forward-invariant subsets
	of $X$ is empty, and $h_{\mathrm{CR}}(f)=0$ under the convention
	that the supremum of this empty family is zero.
\end{example}


\section{Disjoint systems on hyperspaces}

\subsection*{Disjoint $\mathcal{A}$-transitivity and disjoint
	$\mathcal{A}$-topological recurrence on $\mathcal{K}(X)$}

\begin{theorem}\label{disjoint-1}
	Let $\mathcal{A}$ be a proper Furstenberg family and let
	$f_1,\ldots,f_N$ be continuous self-maps of a topological space $X$.
	The following statements are equivalent.
	\begin{enumerate}
		\item[(1)] For every $m\in\mathbb{N}$, the maps
		$f_1^{(m)},\ldots,f_N^{(m)}$ are disjoint
		$\mathcal{A}$-transitive on $X^m$.
		\item[(2)] For every $m\in\mathbb{N}$, the maps
		$\overline{f}_1^{(m)},\ldots,\overline{f}_N^{(m)}$ are disjoint
		$\mathcal{A}$-transitive on $\mathcal{K}(X)^m$.
	\end{enumerate}
\end{theorem}

\begin{proof}
	For both implications, it suffices to consider nonempty basic open
	sets. Indeed, enlarging any of the open sets preserves every
	disjoint hitting time, and $\mathcal{A}$ is upward hereditary.
	
	Assume \textup{(1)} and fix $m\in\mathbb{N}$. Consider nonempty
	basic open sets $W_0,\ldots,W_N$ in $\mathcal{K}(X)^m$ of the form
	\[
	W_i=\prod_{j=1}^m \mathcal{V}(U_{i,1,j},\ldots,U_{i,k,j}),
	\qquad 0\leq i\leq N,
	\]
	where each $U_{i,\ell,j}$ is a nonempty open subset of $X$.
	We may use the same number $k$ in every Vietoris neighbourhood,
	since repeating an entry leaves the neighbourhood unchanged.
	
	Set $M=km$. For each $0\leq i\leq N$, the open sets
	$U_{i,\ell,j}$ determine the rectangle
	$\prod_{j=1}^m\prod_{\ell=1}^k U_{i,\ell,j}$ in $X^M$.
	Since $f_1^{(M)},\ldots,f_N^{(M)}$ act coordinatewise and are
	disjoint $\mathcal{A}$-transitive, the set
	\[
	E:=\left\{n\in\mathbb{N}:
	U_{0,\ell,j}\cap\bigcap_{i=1}^N f_i^{-n}(U_{i,\ell,j})
	\ne\varnothing \text{ for every }j,\ell
	\right\}
	\]
	belongs to $\mathcal{A}$.
	
	Fix $n\in E$. For each $1\leq j\leq m$ and $1\leq\ell\leq k$,
	choose
	\[
	x_{\ell,j}\in U_{0,\ell,j}\cap
	\bigcap_{i=1}^N f_i^{-n}(U_{i,\ell,j})
	\]
	and set $K_j=\{x_{1,j},\ldots,x_{k,j}\}$. For each $j$, the set
	$K_j$ is contained in $\bigcup_{\ell=1}^k U_{0,\ell,j}$ and meets
	each $U_{0,\ell,j}$. Likewise, for every $1\leq i\leq N$,
	the set $f_i^n(K_j)$ is contained in $\bigcup_{\ell=1}^k U_{i,\ell,j}$
	and meets each $U_{i,\ell,j}$ at $f_i^n(x_{\ell,j})$.
	Thus the tuple $K=(K_1,\ldots,K_m)$ belongs to $W_0$ and
	$(\overline{f}_i^{(m)})^n(K)\in W_i$ for every $i$. It follows that
	\[
	E\subseteq
	\left\{n\in\mathbb{N}:
	W_0\cap\bigcap_{i=1}^N(\overline{f}_i^{(m)})^{-n}(W_i)
	\ne\varnothing
	\right\}.
	\]
	The set on the right therefore belongs to $\mathcal{A}$, which
	proves \textup{(2)}.
	
	Conversely, assume \textup{(2)} and fix $m\in\mathbb{N}$. Let
	$Z_i=\prod_{j=1}^m U_{i,j}$, $0\leq i\leq N$, be nonempty open
	rectangles in $X^m$. For each $i$, consider the nonempty open set
	$W_i=\prod_{j=1}^m\mathcal{V}(U_{i,j})$ in $\mathcal{K}(X)^m$.
	By \textup{(2)}, the set
	\[
	E:=\left\{n\in\mathbb{N}:
	W_0\cap\bigcap_{i=1}^N(\overline{f}_i^{(m)})^{-n}(W_i)
	\ne\varnothing
	\right\}
	\]
	belongs to $\mathcal{A}$.
	
	Fix $n\in E$ and choose a tuple $(K_1,\ldots,K_m)$ in the
	intersection defining $E$. For each $1\leq j\leq m$, we have
	\[
	K_j\in\mathcal{V}(U_{0,j})\cap
	\bigcap_{i=1}^N \overline{f}_i^{-n}(\mathcal{V}(U_{i,j})).
	\]
	Since $\mathcal{V}(U)$ consists of the nonempty compact subsets
	of $U$, this gives $K_j\subseteq U_{0,j}$ and
	$f_i^n(K_j)\subseteq U_{i,j}$ for every $i,j$. Choose $x_j\in K_j$
	for each $j$. Then $q=(x_1,\ldots,x_m)$ belongs to $Z_0$ and
	$(f_i^{(m)})^n(q)\in Z_i$ for every $1\leq i\leq N$. Consequently,
	\[
	E\subseteq
	\left\{n\in\mathbb{N}:
	Z_0\cap\bigcap_{i=1}^N(f_i^{(m)})^{-n}(Z_i)
	\ne\varnothing
	\right\}.
	\]
	The set on the right belongs to $\mathcal{A}$ by upward heredity.
	This proves \textup{(1)} for every $m\in\mathbb{N}$.
\end{proof}

\begin{question}
	Let $N\geq 2$ and let $f_1,\ldots,f_N$ be continuous self-maps
	of a topological space $X$. If the hyperextensions
	$\overline f_1,\ldots,\overline f_N$ are disjoint transitive on
	$\mathcal{K}(X)$, must they be disjoint weakly mixing?
\end{question}

For disjoint recurrence, the same basic open set serves as both
the source and the target. A return to a Vietoris neighborhood
therefore keeps all the images of the compact set within the same
union of open sets. When the maps commute, a point that moves
from one of these open sets to another allows us to relate their
disjoint return times.

\begin{theorem}\label{prod-d}
	Let $\mathcal{A}$ be a Furstenberg family and let $f_1,\ldots,f_N$
	be continuous self-maps of a topological space $X$, with $N\geq 2$.
	The following statements are equivalent.
	\begin{enumerate}
		\item[(1)] For every $m\in\mathbb{N}$, the maps
		$f_1^{(m)},\ldots,f_N^{(m)}$ are disjoint
		$\mathcal{A}$-topologically recurrent on $X^m$.
		\item[(2)] For every $m\in\mathbb{N}$, the maps
		$\overline f_1^{(m)},\ldots,\overline f_N^{(m)}$ are disjoint
		$\mathcal{A}$-topologically recurrent on $\mathcal{K}(X)^m$.
	\end{enumerate}
	If $f_1,\ldots,f_N$ commute pairwise, these statements are also
	equivalent to the following.
	\begin{enumerate}
		\item[(3)] The maps $\overline f_1,\ldots,\overline f_N$
		are disjoint $\mathcal{A}$-topologically recurrent on
		$\mathcal{K}(X)$.
	\end{enumerate}
\end{theorem}

\begin{proof}
	It suffices to verify the recurrence condition on nonempty basic
	open sets. Indeed, enlarging an open set preserves every disjoint
	return time, and $\mathcal{A}$ is upward hereditary.
	
	Assume \textup{(1)} and fix $m\in\mathbb{N}$. Let
	$W=\prod_{j=1}^m W_j$ be a basic open rectangle in
	$\mathcal{K}(X)^m$, where
	\[
	W_j=\mathcal{V}(U_{1,j},\ldots,U_{k,j}),\qquad 1\leq j\leq m,
	\]
	and every $U_{\ell,j}$ is a nonempty open subset of $X$.
	We may use the same number $k$ for every $j$, since repeating
	an entry leaves a Vietoris neighbourhood unchanged. Set $r=mk$
	and consider the open rectangle
	\[
	Z=\prod_{j=1}^m\prod_{\ell=1}^k U_{\ell,j}\subseteq X^r.
	\]
	By applying \textup{(1)} on $X^r$, we obtain
	\[
	E:=\left\{n\in\mathbb{N}:
	Z\cap\bigcap_{i=1}^N(f_i^{(r)})^{-n}(Z)\ne\varnothing
	\right\}\in\mathcal{A}.
	\]
	
	Fix $n\in E$. Since the product maps act coordinatewise, for
	each $j$ and $\ell$ we can choose
	\[
	x_{\ell,j}\in U_{\ell,j}\cap
	\bigcap_{i=1}^N f_i^{-n}(U_{\ell,j}).
	\]
	Set $K_j=\{x_{1,j},\ldots,x_{k,j}\}$. Both $K_j$ and each
	$f_i^n(K_j)$ are contained in $\bigcup_{\ell=1}^k U_{\ell,j}$
	and meet every $U_{\ell,j}$. Hence the tuple $(K_1,\ldots,K_m)$
	belongs to $W$ and returns to $W$ under all the product
	hyperextensions at time $n$. Thus
	\[
	E\subseteq\left\{n\in\mathbb{N}:
	W\cap\bigcap_{i=1}^N
	(\overline f_i^{(m)})^{-n}(W)\ne\varnothing
	\right\}.
	\]
	The set on the right belongs to $\mathcal{A}$, which proves
	\textup{(2)}.
	
	Conversely, assume \textup{(2)} and fix $m\in\mathbb{N}$. Let
	$V=U_1\times\cdots\times U_m$ be a nonempty open rectangle in
	$X^m$. Consider the corresponding rectangle
	$G=\mathcal{V}(U_1)\times\cdots\times\mathcal{V}(U_m)$ in
	$\mathcal{K}(X)^m$. By \textup{(2)},
	\[
	E:=\left\{n\in\mathbb{N}:
	G\cap\bigcap_{i=1}^N
	(\overline f_i^{(m)})^{-n}(G)\ne\varnothing
	\right\}\in\mathcal{A}.
	\]
	For $n\in E$, choose a tuple $(K_1,\ldots,K_m)$ in this
	intersection. Then $K_j\subseteq U_j$ and
	$f_i^n(K_j)\subseteq U_j$ for every $i$ and $j$. Choosing
	$x_j\in K_j$ for each $j$ gives a point $(x_1,\ldots,x_m)$
	that returns to $V$ under all the product maps at time $n$.
	Consequently,
	\[
	E\subseteq\left\{n\in\mathbb{N}:
	V\cap\bigcap_{i=1}^N(f_i^{(m)})^{-n}(V)\ne\varnothing
	\right\}.
	\]
	Upward heredity gives \textup{(1)}. Taking $m=1$ in \textup{(2)}
	also gives \textup{(3)}.
	
	Now suppose that the maps commute pairwise and that \textup{(3)}
	holds. We prove \textup{(1)} by induction on $m$. For $m=1$,
	let $U\subseteq X$ be nonempty and open. By \textup{(3)},
	\[
	E:=\left\{n\in\mathbb{N}:
	\mathcal{V}(U)\cap
	\bigcap_{i=1}^N \overline f_i^{-n}(\mathcal{V}(U))
	\ne\varnothing
	\right\}\in\mathcal{A}.
	\]
	For each $n\in E$, there is a nonempty compact set $K_n\subseteq U$
	such that $f_i^n(K_n)\subseteq U$ for all $i$. Any point of $K_n$
	therefore belongs to $U\cap\bigcap_{i=1}^N f_i^{-n}(U)$. The
	disjoint return-time set of $U$ contains $E$ and hence belongs to
	$\mathcal{A}$.
	
	Let $m\geq 2$ and assume that the product maps are disjoint
	$\mathcal{A}$-topologically recurrent on $X^{m-1}$. Fix a
	nonempty open rectangle $W=\prod_{j=1}^m U_j$ in $X^m$. Since
	each coordinate can be chosen independently, the disjoint
	return-time set of $W$ is
	\[
	G:=\bigcap_{j=1}^m
	\left\{n\in\mathbb{N}:
	U_j\cap\bigcap_{i=1}^N f_i^{-n}(U_j)\ne\varnothing
	\right\}.
	\]
	Consider $Z=\mathcal{V}(U_1,\ldots,U_m)$. By \textup{(3)},
	\[
	F:=\left\{n\in\mathbb{N}:
	Z\cap\bigcap_{i=1}^N\overline f_i^{-n}(Z)\ne\varnothing
	\right\}\in\mathcal{A}.
	\]
	
	\smallskip
	\noindent\textit{Case 1.} If $F\subseteq G$, then $G\in\mathcal{A}$
	by upward heredity.
	
	\smallskip
	\noindent\textit{Case 2.} Suppose $F\not\subseteq G$ and choose
	$n_0\in F\setminus G$. There is an index $j_0\in\{1,\ldots,m\}$
	such that
	\[
	U_{j_0}\cap\bigcap_{i=1}^N f_i^{-n_0}(U_{j_0})=\varnothing.
	\]
	Choose $K\in Z\cap\bigcap_{i=1}^N\overline f_i^{-n_0}(Z)$ and
	$x_0\in K\cap U_{j_0}$. For some $i_0\in\{1,\ldots,N\}$, we have
	$f_{i_0}^{n_0}(x_0)\notin U_{j_0}$. Since $f_{i_0}^{n_0}(K)$
	is contained in $\bigcup_{j=1}^m U_j$, there is an index
	$k_0\in\{1,\ldots,m\}\setminus\{j_0\}$ such that
	$f_{i_0}^{n_0}(x_0)\in U_{k_0}$. Thus
	\[
	A:=U_{j_0}\cap f_{i_0}^{-n_0}(U_{k_0})
	\]
	is a nonempty open set.
	
	Replace $U_{j_0}$ and $U_{k_0}$ by the single open set $A$.
	The resulting rectangle has $m-1$ factors, so the induction
	hypothesis gives
	\[
	\begin{aligned}
		D:={}&
		\left\{n\in\mathbb{N}:
		A\cap\bigcap_{i=1}^N f_i^{-n}(A)\ne\varnothing
		\right\}\\
		&{}\cap
		\bigcap_{\substack{1\leq j\leq m\\j\notin\{j_0,k_0\}}}
		\left\{n\in\mathbb{N}:
		U_j\cap\bigcap_{i=1}^N f_i^{-n}(U_j)\ne\varnothing
		\right\}
		\in\mathcal{A}.
	\end{aligned}
	\]
	When $m=2$, the rectangle is $A$ itself and the second
	intersection imposes no additional condition.
	
	Fix $n\in D$ and choose $x\in A\cap\bigcap_{i=1}^N f_i^{-n}(A)$.
	Since $A\subseteq U_{j_0}$, the point $x$ witnesses a disjoint
	return to $U_{j_0}$ at time $n$. To obtain a return to $U_{k_0}$
	at the same time, set $y=f_{i_0}^{n_0}(x)\in U_{k_0}$.
	By commutativity and the fact that $f_i^n(x)\in A$, we have
	\[
	f_i^n(y)
	=f_{i_0}^{n_0}\bigl(f_i^n(x)\bigr)\in U_{k_0},
	\qquad 1\leq i\leq N.
	\]
	Thus $n$ is also a disjoint return time to $U_{k_0}$.
	The returns to every remaining $U_j$ follow from the definition
	of $D$. Hence $D\subseteq G$, and $G\in\mathcal{A}$.
	
	In both cases, the disjoint return-time set of $W$ belongs to
	$\mathcal{A}$. This completes the induction and proves
	\textup{(1)} for every $m\in\mathbb{N}$.
\end{proof}


\subsection{Disjoint $\mathcal{A}$-transitivity and disjoint
	$\mathcal{A}$-topological recurrence on $\mathcal{C}(X)$}

On a locally convex space, the closed convex hull map connects
finite subsets of $X$ with compact convex sets. The filter
assumption supplies the common times needed to pass from the
base space to its finite Cartesian powers.

\begin{theorem}\label{disjoint-transitive}
	Let $\mathcal{A}$ be a proper filter on $\mathbb{N}$ and let
	$T_1,\ldots,T_N$ be continuous linear operators on a locally
	convex space $X$. The following statements are equivalent.
	\begin{enumerate}
		\item[(1)] $T_1,\ldots,T_N$ are disjoint
		$\mathcal{A}$-transitive on $X$.
		\item[(2)] $\overline{T}_1,\ldots,\overline{T}_N$ are
		disjoint $\mathcal{A}$-transitive on $\mathcal{K}(X)$.
		\item[(3)] $\widetilde{T}_1,\ldots,\widetilde{T}_N$ are
		disjoint $\mathcal{A}$-transitive on $\mathcal{C}(X)$.
	\end{enumerate}
\end{theorem}

\begin{proof}
	Assume \textup{(1)} and fix $m\in\mathbb{N}$. For
	$0\leq i\leq N$, let $Z_i=\prod_{j=1}^m U_{i,j}$ be a
	nonempty open rectangle in $X^m$. Since the product maps act
	coordinatewise, the disjoint hitting-time set for
	$Z_0,\ldots,Z_N$ is
	\[
	\bigcap_{j=1}^m
	\left\{n\in\mathbb{N}:
	U_{0,j}\cap\bigcap_{i=1}^N T_i^{-n}(U_{i,j})
	\ne\varnothing
	\right\}.
	\]
	By \textup{(1)}, each set in this intersection belongs to
	$\mathcal{A}$. The intersection itself therefore belongs to
	$\mathcal{A}$, since $\mathcal{A}$ is a filter. Open rectangles
	form a basis for $X^m$, so upward heredity gives disjoint
	$\mathcal{A}$-transitivity of $T_1^{(m)},\ldots,T_N^{(m)}$
	for every $m\in\mathbb{N}$. Theorem~\ref{disjoint-1} now gives
	\textup{(2)}.
	
	Suppose that \textup{(2)} holds. The finite members of
	$\mathcal{K}(X)$ form a dense subspace $\mathbb{F}(X)$, since
	every basic Vietoris neighbourhood contains a finite set
	obtained by choosing a point in each of its defining open sets.
	Each $\overline{T}_i$ leaves $\mathbb{F}(X)$ invariant.
	By Lemma~\ref{semi-conju}, the map $S|_{\mathbb{F}(X)}$ is
	continuous, has dense range in $\mathcal{C}(X)$, and intertwines
	the restriction of $\overline{T}_i$ with $\widetilde{T}_i$ for
	each $i$.
	
	Let $W_0,\ldots,W_N$ be nonempty open subsets of $\mathcal{C}(X)$.
	For each $i$, the inverse image of $W_i$ under
	$S|_{\mathbb{F}(X)}$ is nonempty and open in $\mathbb{F}(X)$.
	Choose an open set $V_i\subseteq\mathcal{K}(X)$ such that
	\[
	V_i\cap\mathbb{F}(X)
	=\bigl(S|_{\mathbb{F}(X)}\bigr)^{-1}(W_i),
	\qquad 0\leq i\leq N.
	\]
	By \textup{(2)},
	\[
	E:=\left\{n\in\mathbb{N}:
	V_0\cap\bigcap_{i=1}^N\overline{T}_i^{-n}(V_i)
	\ne\varnothing
	\right\}\in\mathcal{A}.
	\]
	For each $n\in E$, the intersection defining $E$ is open and
	nonempty, so it contains a finite set $K$. Then $S(K)\in W_0$.
	Moreover, $\overline{T}_i^n(K)$ is finite and belongs to $V_i$,
	so
	\[
	\widetilde{T}_i^n(S(K))=S(\overline{T}_i^n(K))\in W_i,
	\qquad 1\leq i\leq N.
	\]
	The disjoint hitting-time set for $W_0,\ldots,W_N$ therefore
	contains $E$ and belongs to $\mathcal{A}$. This proves
	\textup{(3)}.
	
	Finally, assume \textup{(3)} and let $U_0,\ldots,U_N$ be
	nonempty open subsets of $X$. For each $0\leq i\leq N$, the set
	$W_i=\mathcal{V}(U_i)\cap\mathcal{C}(X)$ is open in
	$\mathcal{C}(X)$ and contains the singleton of any point of
	$U_i$. By \textup{(3)},
	\[
	E:=\left\{n\in\mathbb{N}:
	W_0\cap\bigcap_{i=1}^N\widetilde{T}_i^{-n}(W_i)
	\ne\varnothing
	\right\}\in\mathcal{A}.
	\]
	Fix $n\in E$ and choose a compact convex set $K$ in the
	intersection defining $E$. Then $K\subseteq U_0$ and
	$T_i^n(K)\subseteq U_i$ for every $i$. Any point $x\in K$
	therefore belongs to $U_0\cap\bigcap_{i=1}^N T_i^{-n}(U_i)$.
	Consequently,
	\[
	E\subseteq F:=
	\left\{n\in\mathbb{N}:
	U_0\cap\bigcap_{i=1}^N T_i^{-n}(U_i)\ne\varnothing
	\right\}.
	\]
	By upward heredity, $F\in\mathcal{A}$, which proves \textup{(1)}.
\end{proof}

\begin{theorem} \label{topologically-recurrent}
	Let $\mathcal{A}$ be a proper filter on $\mathbb{N}$ and let
	$T_1,\ldots,T_N$ be continuous linear operators on a locally
	convex space $X$. The following statements are equivalent.
	\begin{enumerate}
		\item[(1)] $T_1,\ldots,T_N$ are disjoint
		$\mathcal{A}$-topologically recurrent on $X$.
		\item[(2)] $\overline{T}_1,\ldots,\overline{T}_N$ are
		disjoint $\mathcal{A}$-topologically recurrent on
		$\mathcal{K}(X)$.
		\item[(3)] $\widetilde{T}_1,\ldots,\widetilde{T}_N$ are
		disjoint $\mathcal{A}$-topologically recurrent on
		$\mathcal{C}(X)$.
	\end{enumerate}
\end{theorem}

\begin{proof}
	Assume \textup{(1)} and let $U_1\times\cdots\times U_m$ be a
	nonempty open rectangle in $X^m$, where $m\in\mathbb{N}$.
	Its disjoint return-time set is
	\[
	\bigcap_{j=1}^m
	\left\{n\in\mathbb{N}:
	U_j\cap\bigcap_{i=1}^N T_i^{-n}(U_j)\ne\varnothing
	\right\}.
	\]
	Each set in this intersection belongs to $\mathcal{A}$ by
	\textup{(1)}. Hence their intersection belongs to $\mathcal{A}$.
	By upward heredity, $T_1^{(m)},\ldots,T_N^{(m)}$ are disjoint
	$\mathcal{A}$-topologically recurrent for every
	$m\in\mathbb{N}$.
	
	The forward construction of Theorem~\ref{prod-d} now gives
	\textup{(2)}. Indeed, given a basic Vietoris neighbourhood
	$\mathcal{V}(U_1,\ldots,U_m)$, fix a disjoint return time $n$
	of $U_1\times\cdots\times U_m$ and choose $x_j\in U_j$ with
	$T_i^n(x_j)\in U_j$ for every $i$ and $j$. Then
	$\{x_1,\ldots,x_m\}$ and each of its images under
	$\overline{T}_i^n$ belong to $\mathcal{V}(U_1,\ldots,U_m)$.
	Thus the disjoint return-time set of this neighbourhood
	contains that of the rectangle and belongs to $\mathcal{A}$.
	
	Suppose now that \textup{(2)} holds, and let $W$ be a nonempty
	open subset of $\mathcal{C}(X)$. By Lemma~\ref{semi-conju},
	the inverse image of $W$ under $S|_{\mathbb{F}(X)}$ is nonempty
	and open in $\mathbb{F}(X)$. Choose an open set
	$V\subseteq\mathcal{K}(X)$ such that
	\[
	V\cap\mathbb{F}(X)
	=\bigl(S|_{\mathbb{F}(X)}\bigr)^{-1}(W).
	\]
	By \textup{(2)},
	\[
	E:=\left\{n\in\mathbb{N}:
	V\cap\bigcap_{i=1}^N\overline{T}_i^{-n}(V)\ne\varnothing
	\right\}\in\mathcal{A}.
	\]
	For $n\in E$, choose a finite set $K$ in the intersection
	defining $E$. This is possible because the intersection is open
	and $\mathbb{F}(X)$ is dense in $\mathcal{K}(X)$. Both $K$ and
	each $\overline{T}_i^n(K)$ belong to $V\cap\mathbb{F}(X)$.
	It follows that $S(K)\in W$ and
	$\widetilde{T}_i^n(S(K))=S(\overline{T}_i^n(K))\in W$ for
	every $i$. The disjoint return-time set of $W$ therefore
	contains $E$ and belongs to $\mathcal{A}$, proving \textup{(3)}.
	
	Finally, assume \textup{(3)} and let $U\subseteq X$ be
	nonempty and open. Then $W=\mathcal{V}(U)\cap\mathcal{C}(X)$
	is a nonempty open subset of $\mathcal{C}(X)$, and
	\[
	E:=\left\{n\in\mathbb{N}:
	W\cap\bigcap_{i=1}^N\widetilde{T}_i^{-n}(W)\ne\varnothing
	\right\}\in\mathcal{A}.
	\]
	For each $n\in E$, there is a compact convex set $K\subseteq U$
	such that $T_i^n(K)\subseteq U$ for all $i$. Choosing any
	$x\in K$ gives $x\in U\cap\bigcap_{i=1}^N T_i^{-n}(U)$.
	Thus
	\[
	E\subseteq F:=
	\left\{n\in\mathbb{N}:
	U\cap\bigcap_{i=1}^N T_i^{-n}(U)\ne\varnothing
	\right\}.
	\]
	Hence $F\in\mathcal{A}$, which proves \textup{(1)}.
\end{proof}

\begin{remark}
Question~6.2 of Álvarez, López-Martínez and Peris
\cite{alvarez2025recurrence} asks whether topological
$(\ell,\mathcal A)$-recurrence of $\overline T$ on $\mathcal K(X)$
is equivalent to that of $\widetilde T$ on $\mathcal C(X)$ for a
continuous linear operator $T$ on a complete locally convex space.
One implication holds for every Furstenberg family $\mathcal A$.
Indeed, in the proof of $(2)\Rightarrow(3)$ above, the passage from
$\mathcal K(X)$ to $\mathcal C(X)$ uses the convex hull map on finite
sets and only requires that $\mathcal A$ be upward hereditary.
For the converse, our proof uses closure under finite intersections
to obtain common return times for finitely many open sets.

Thus, for every proper filter $\mathcal A$, the preceding theorem
gives the equivalence in Question~6.2 for all $\ell\geq 1$.%
\footnote{In \cite{alvarez2025recurrence}, return times are taken in
$\mathbb N_0$. If $\mathcal H$ is a proper filter on $\mathbb N_0$
and $\{0\}\notin\mathcal H$, then
$\mathcal A=\{B\subseteq\mathbb N : B\cup\{0\}\in\mathcal H\}$
is the corresponding proper filter on $\mathbb N$. If
$\{0\}\in\mathcal H$, both recurrence conditions hold automatically,
since every return-time set contains $0$.}
To see this, apply $(2)\Leftrightarrow(3)$ to the tuple
$(T,T^2,\ldots,T^\ell)$ for $\ell\geq 2$. A disjoint return at time
$m$ for this tuple is precisely a return of the same point to the
given open set at times $m,2m,\ldots,\ell m$. This identification
holds on both hyperspaces because
$\overline{T^j}=(\overline T)^j$ and
$\widetilde{T^j}=(\widetilde T)^j$.
For $\ell=1$, one may apply the theorem to the tuple $(T,T)$.
\end{remark}


\subsection{\texorpdfstring{Disjoint transitivity and recurrence on
		$\mathcal{F}(X)$}{Disjoint transitivity and recurrence on F(X)}}

We now pass from compact sets to fuzzy sets. Throughout this
subsection, $\mathcal{F}(X)$ consists of normal upper
semicontinuous fuzzy sets with compact support. A common
partition of $[0,1]$ allows us to approximate a finite collection
of fuzzy sets by controlling their cuts at finitely many levels.
This is the finite-cut construction used for a single map in
\cite[Theorem~4.1]{alvarez2025recurrence}. In the disjoint
setting, the product hyperextensions provide a common time for
all the cuts and all the maps.

\begin{theorem}\label{fuzzy-disjoint-transitivity}
	Let $\mathcal{A}$ be a proper Furstenberg family and let
	$f_1,\ldots,f_N$ be continuous self-maps of a metric space $X$.
	The following statements are equivalent.
	\begin{enumerate}
		\item[(1)] For every $m\in\mathbb{N}$, the maps
		$f_1^{(m)},\ldots,f_N^{(m)}$ are disjoint
		$\mathcal{A}$-transitive on $X^m$.
		\item[(2)] For every $m\in\mathbb{N}$, the maps
		$\overline{f}_1^{(m)},\ldots,\overline{f}_N^{(m)}$ are
		disjoint $\mathcal{A}$-transitive on $\mathcal{K}(X)^m$.
		\item[(3)] For every $m\in\mathbb{N}$, the maps
		$\hat{f}_1^{(m)},\ldots,\hat{f}_N^{(m)}$ are disjoint
		$\mathcal{A}$-transitive on $\mathcal{F}_\infty(X)^m$.
		\item[(4)] For every $m\in\mathbb{N}$, the maps
		$\hat{f}_1^{(m)},\ldots,\hat{f}_N^{(m)}$ are disjoint
		$\mathcal{A}$-transitive on $\mathcal{F}_0(X)^m$.
	\end{enumerate}
\end{theorem}

\begin{proof}
	The equivalence of \textup{(1)} and \textup{(2)} is
	Theorem~\ref{disjoint-1}. For the remaining implications, it
	suffices to consider products of open balls with a common radius.
	Such products form a basis, and enlarging any source or target
	set preserves every disjoint hitting time.
	
	Assume \textup{(2)} and fix $m\in\mathbb{N}$. Consider
	\[
	W_i=\prod_{j=1}^m B_\infty(u_{i,j},\epsilon),
	\qquad 0\leq i\leq N,
	\]
	where $u_{i,j}\in\mathcal{F}(X)$ and $\epsilon>0$. By
	Lemma~\ref{parti}, there is a common partition
	$0=\alpha_0<\alpha_1<\cdots<\alpha_L=1$ for which
	\[
	d_H([u_{i,j}]_\alpha,[u_{i,j}]_{\alpha_\ell})
	\leq \frac{\epsilon}{3}
	\qquad
	\bigl(\alpha\in(\alpha_{\ell-1},\alpha_\ell],\ 2\leq\ell\leq L\bigr)
	\]
	for every $i,j$. The bound at the $0$-cut in the lemma gives
	the same estimate on $[0,\alpha_1]$ with $\ell=1$, since
	$[u_{i,j}]_{\alpha_1}\subseteq [u_{i,j}]_\alpha
	\subseteq [u_{i,j}]_0$ for $0\leq\alpha\leq\alpha_1$.
	
	Consider the open rectangles
	\[
	Z_i=\prod_{j=1}^m\prod_{\ell=1}^L
	B_H\!\left([u_{i,j}]_{\alpha_\ell},\frac{\epsilon}{3}\right)
	\subseteq\mathcal{K}(X)^{mL},
	\qquad 0\leq i\leq N.
	\]
	By \textup{(2)}, the set
	\[
	E:=\left\{n\in\mathbb{N}:
	Z_0\cap\bigcap_{i=1}^N(\overline{f}_i^{(mL)})^{-n}(Z_i)
	\ne\varnothing
	\right\}
	\]
	belongs to $\mathcal{A}$. Fix $n\in E$. Choosing a tuple
	$(K_{j,\ell})_{j,\ell}$ in the intersection defining $E$ gives
	nonempty compact sets satisfying
	\[
	\begin{aligned}
		d_H(K_{j,\ell},[u_{0,j}]_{\alpha_\ell})
		&<\frac{\epsilon}{3},\\
		d_H(\overline{f}_i^n(K_{j,\ell}),[u_{i,j}]_{\alpha_\ell})
		&<\frac{\epsilon}{3}
		\qquad (1\leq i\leq N).
	\end{aligned}
	\]
	For each $j$, define
	\[
	\eta_j=\max_{1\leq\ell\leq L}
	\bigl(\alpha_\ell\chi_{K_{j,\ell}}\bigr).
	\]
	This function is upper semicontinuous, has compact support
	$\bigcup_{\ell=1}^L K_{j,\ell}$, and attains $1$ on $K_{j,L}$.
	For $\alpha\in(\alpha_{\ell-1},\alpha_\ell]$, its $\alpha$-cut is
	$\bigcup_{s=\ell}^L K_{j,s}$. At level zero this formula holds
	with $\ell=1$. By Proposition~\ref{propiedades}, the corresponding
	cut of $\hat{f}_i^n(\eta_j)$ is $\bigcup_{s=\ell}^L
	\overline{f}_i^n(K_{j,s})$.
	
	The Hausdorff distance between two finite unions of paired compact
	sets is at most the maximum of the distances between the paired
	sets. Indeed, a point of either union belongs to one member of
	that union, and its distance to the other union is bounded by
	its distance to the corresponding member. Since the cuts are
	nested, $[u_{i,j}]_{\alpha_\ell}
	=\bigcup_{s=\ell}^L[u_{i,j}]_{\alpha_s}$. Thus
	\[
	\begin{aligned}
		d_H([\eta_j]_{\alpha_\ell},[u_{0,j}]_{\alpha_\ell})
		&\leq\max_{\ell\leq s\leq L}
		d_H(K_{j,s},[u_{0,j}]_{\alpha_s})
		<\frac{\epsilon}{3},\\
		d_H([\hat{f}_i^n(\eta_j)]_{\alpha_\ell},[u_{i,j}]_{\alpha_\ell})
		&\leq\max_{\ell\leq s\leq L}
		d_H(\overline{f}_i^n(K_{j,s}),[u_{i,j}]_{\alpha_s})
		<\frac{\epsilon}{3}.
	\end{aligned}
	\]
	For $\alpha\in(\alpha_{\ell-1},\alpha_\ell]$, the cuts of
	$\eta_j$ and $\hat{f}_i^n(\eta_j)$ at $\alpha$ coincide with
	their cuts at $\alpha_\ell$. Comparing with the cuts of
	$u_{0,j}$ and $u_{i,j}$ at $\alpha_\ell$ and using the triangle
	inequality gives
	\[
	d_H([\eta_j]_\alpha,[u_{0,j}]_\alpha)\leq\frac{2\epsilon}{3},
	\qquad
	d_H([\hat{f}_i^n(\eta_j)]_\alpha,[u_{i,j}]_\alpha)
	\leq\frac{2\epsilon}{3}.
	\]
	The same estimates hold at $\alpha=0$ by comparison with
	$\alpha_1$. Taking the supremum over $\alpha\in[0,1]$ shows that
	$\eta=(\eta_1,\ldots,\eta_m)$ belongs to $W_0$ and that
	$(\hat{f}_i^{(m)})^n(\eta)\in W_i$ for every $i$. Consequently,
	\[
	E\subseteq\left\{n\in\mathbb{N}:
	W_0\cap\bigcap_{i=1}^N(\hat{f}_i^{(m)})^{-n}(W_i)
	\ne\varnothing
	\right\}.
	\]
	The set on the right belongs to $\mathcal{A}$ by upward heredity,
	which proves \textup{(3)}.
	
	Since $d_0\leq d_\infty$, every open set in $\mathcal{F}_0(X)^m$
	is open in $\mathcal{F}_\infty(X)^m$. Thus \textup{(3)} implies
	\textup{(4)}.
	
	Finally, assume \textup{(4)} and let
	$Z_i=\prod_{j=1}^m B_H(K_{i,j},\epsilon)$, $0\leq i\leq N$,
	be open rectangles in $\mathcal{K}(X)^m$. By \textup{(4)}, the
	set of times $n$ for which, for every $j$, there is a fuzzy set
	$\eta_j$ satisfying
	\[
	d_0(\eta_j,\chi_{K_{0,j}})<\epsilon,
	\qquad
	d_0(\hat{f}_i^n(\eta_j),\chi_{K_{i,j}})<\epsilon
	\quad (1\leq i\leq N)
	\]
	belongs to $\mathcal{A}$. Indeed, this is the disjoint hitting-time
	set of the products of $d_0$-balls centred at the characteristic
	functions. By Proposition~\ref{igualdademetricas}, the same
	inequalities hold with $d_\infty$. In particular, the cuts at
	level $1$ satisfy
	\[
	d_H([\eta_j]_1,K_{0,j})<\epsilon,
	\qquad
	d_H(\overline{f}_i^n([\eta_j]_1),K_{i,j})<\epsilon,
	\]
	where the second inequality uses Proposition~\ref{propiedades}.
	It follows that $([\eta_1]_1,\ldots,[\eta_m]_1)$ belongs to
	$Z_0\cap\bigcap_{i=1}^N(\overline{f}_i^{(m)})^{-n}(Z_i)$.
	Thus the disjoint hitting-time set for $Z_0,\ldots,Z_N$
	contains a member of $\mathcal{A}$, proving \textup{(2)}.
\end{proof}

For recurrence, the approximation starts and ends at the same
fuzzy sets. The argument still takes place in the product
$\mathcal{K}(X)^{mL}$, where a single return time works
simultaneously for the $L$ cuts in each coordinate.

\begin{theorem}\label{fuzzy-disjoint-recurrence}
	Let $N\geq 2$, let $\mathcal{A}$ be a Furstenberg family, and
	let $f_1,\ldots,f_N$ be continuous self-maps of a metric space
	$X$. The following statements are equivalent.
	\begin{enumerate}
		\item[(1)] For every $m\in\mathbb{N}$, the maps
		$f_1^{(m)},\ldots,f_N^{(m)}$ are disjoint
		$\mathcal{A}$-topologically recurrent on $X^m$.
		\item[(2)] For every $m\in\mathbb{N}$, the maps
		$\overline{f}_1^{(m)},\ldots,\overline{f}_N^{(m)}$ are
		disjoint $\mathcal{A}$-topologically recurrent on
		$\mathcal{K}(X)^m$.
		\item[(3)] For every $m\in\mathbb{N}$, the maps
		$\hat{f}_1^{(m)},\ldots,\hat{f}_N^{(m)}$ are disjoint
		$\mathcal{A}$-topologically recurrent on
		$\mathcal{F}_\infty(X)^m$.
		\item[(4)] For every $m\in\mathbb{N}$, the maps
		$\hat{f}_1^{(m)},\ldots,\hat{f}_N^{(m)}$ are disjoint
		$\mathcal{A}$-topologically recurrent on
		$\mathcal{F}_0(X)^m$.
	\end{enumerate}
\end{theorem}

\begin{proof}
	Theorem~\ref{prod-d} gives the equivalence of \textup{(1)} and
	\textup{(2)}. Assume \textup{(2)} and fix a basic open rectangle
	$W=\prod_{j=1}^m B_\infty(u_j,\epsilon)$ in
	$\mathcal{F}_\infty(X)^m$, where $m\in\mathbb{N}$ and
	$\epsilon>0$. Apply Lemma~\ref{parti} to $u_1,\ldots,u_m$
	to obtain a common partition $0=\alpha_0<\cdots<\alpha_L=1$
	such that $d_H([u_j]_\alpha,[u_j]_{\alpha_\ell})\leq\epsilon/3$
	for every $j$, every $2\leq\ell\leq L$, and every
	$\alpha\in(\alpha_{\ell-1},\alpha_\ell]$. As in the transitivity
	proof, the bound at the $0$-cut gives this estimate on
	$[0,\alpha_1]$ with $\ell=1$.
	
	Consider the rectangle
	\[
	Z=\prod_{j=1}^m\prod_{\ell=1}^L
	B_H\!\left([u_j]_{\alpha_\ell},\frac{\epsilon}{3}\right)
	\subseteq\mathcal{K}(X)^{mL}.
	\]
	By \textup{(2)},
	\[
	E:=\left\{n\in\mathbb{N}:
	Z\cap\bigcap_{i=1}^N(\overline{f}_i^{(mL)})^{-n}(Z)
	\ne\varnothing
	\right\}\in\mathcal{A}.
	\]
	Fix $n\in E$. A tuple $(K_{j,\ell})_{j,\ell}$ in the
	intersection defining $E$ satisfies, for every $i,j,\ell$,
	\[
	d_H(K_{j,\ell},[u_j]_{\alpha_\ell})<\frac{\epsilon}{3},
	\qquad
	d_H(\overline{f}_i^n(K_{j,\ell}),[u_j]_{\alpha_\ell})
	<\frac{\epsilon}{3}.
	\]
	Set $\eta_j=\max_{1\leq\ell\leq L}(\alpha_\ell\chi_{K_{j,\ell}})$.
	The compact sets $K_{j,\ell}$ are closed, so $\eta_j$ is upper
	semicontinuous. Its support is their union and it attains $1$
	on $K_{j,L}$. At the partition levels, its cuts and those of
	its images are the unions
	\[
	[\eta_j]_{\alpha_\ell}=\bigcup_{s=\ell}^L K_{j,s},
	\qquad
	[\hat{f}_i^n(\eta_j)]_{\alpha_\ell}
	=\bigcup_{s=\ell}^L\overline{f}_i^n(K_{j,s}).
	\]
	The second identity follows from Proposition~\ref{propiedades}.
	Comparing these unions with
	$[u_j]_{\alpha_\ell}=\bigcup_{s=\ell}^L[u_j]_{\alpha_s}$ gives
	\[
	\begin{aligned}
		d_H([\eta_j]_{\alpha_\ell},[u_j]_{\alpha_\ell})
		&\leq\max_{\ell\leq s\leq L}d_H(K_{j,s},[u_j]_{\alpha_s})
		<\frac{\epsilon}{3},\\
		d_H([\hat{f}_i^n(\eta_j)]_{\alpha_\ell},[u_j]_{\alpha_\ell})
		&\leq\max_{\ell\leq s\leq L}
		d_H(\overline{f}_i^n(K_{j,s}),[u_j]_{\alpha_s})
		<\frac{\epsilon}{3}.
	\end{aligned}
	\]
	On each interval $(\alpha_{\ell-1},\alpha_\ell]$ the two cuts
	on the left are constant, so the triangle inequality and the
	bound for $u_j$ at $\alpha_\ell$ give
	\[
	d_H([\eta_j]_\alpha,[u_j]_\alpha)\leq\frac{2\epsilon}{3},
	\qquad
	d_H([\hat{f}_i^n(\eta_j)]_\alpha,[u_j]_\alpha)
	\leq\frac{2\epsilon}{3}.
	\]
	At level zero, the same estimates follow by using $\alpha_1$.
	Hence $d_\infty(\eta_j,u_j)<\epsilon$ and
	$d_\infty(\hat{f}_i^n(\eta_j),u_j)<\epsilon$ for every $i,j$.
	The tuple $(\eta_1,\ldots,\eta_m)$ therefore belongs to
	$W\cap\bigcap_{i=1}^N(\hat{f}_i^{(m)})^{-n}(W)$. We obtain
	\[
	E\subseteq\left\{n\in\mathbb{N}:
	W\cap\bigcap_{i=1}^N(\hat{f}_i^{(m)})^{-n}(W)\ne\varnothing
	\right\}.
	\]
	The set on the right belongs to $\mathcal{A}$ by upward
	heredity, proving \textup{(3)}.
	
	As before, the inequality $d_0\leq d_\infty$ gives
	\textup{(3)}$\Rightarrow$\textup{(4)}. Assume \textup{(4)} and let
	$Z=\prod_{j=1}^m B_H(K_j,\epsilon)$ be a basic open rectangle
	in $\mathcal{K}(X)^m$. By \textup{(4)}, the disjoint return-time
	set of $\prod_{j=1}^m B_0(\chi_{K_j},\epsilon)$ belongs to
	$\mathcal{A}$. At each such time $n$, choose fuzzy sets $\eta_j$
	with $d_0(\eta_j,\chi_{K_j})<\epsilon$ and
	$d_0(\hat{f}_i^n(\eta_j),\chi_{K_j})<\epsilon$ for all $i,j$.
	Propositions~\ref{igualdademetricas} and~\ref{propiedades} give
	\[
	d_H([\eta_j]_1,K_j)<\epsilon,
	\qquad
	d_H(\overline{f}_i^n([\eta_j]_1),K_j)<\epsilon.
	\]
	Thus $([\eta_1]_1,\ldots,[\eta_m]_1)$ witnesses a disjoint
	return to $Z$ at time $n$. The return-time set of $Z$ contains
	a member of $\mathcal{A}$ and hence belongs to $\mathcal{A}$.
	This proves \textup{(2)} for every $m\in\mathbb{N}$.
\end{proof}

The same comparison applies when the target is prescribed by
continuous maps $h_1,\ldots,h_N$. In the open-set formulation
of $(h_1,\ldots,h_N)\in
d\text{-}\Sigma^{\mathrm{top}}(f_1,\ldots,f_N;\mathcal{A})$,
one requires
\[
\left\{n\in\mathbb{N}:
U_0\cap\bigcap_{i=1}^N f_i^{-n}(U_i)\ne\varnothing
\right\}\in\mathcal{A}
\]
whenever $U_0,\ldots,U_N$ are open and
$U_0\cap\bigcap_{i=1}^N h_i^{-1}(U_i)\ne\varnothing$.
Equivalently, for every nonempty open set $U$ and $\epsilon>0$,
the set of times $n$ for which some $x\in U$ satisfies
$d(f_i^n(x),h_i(x))<\epsilon$ for all $i$ belongs to
$\mathcal{A}$. Indeed, given $x_0\in U$, one can take a
neighbourhood of $x_0$ in $U$ on which every $h_i$ stays within
$\epsilon/2$ of $h_i(x_0)$ and use the balls of radius
$\epsilon/2$ about $h_i(x_0)$ as targets. Conversely, if $x_0$
witnesses the open-set condition for the maps $h_i$, choose
$\epsilon>0$ so that the balls of radius $2\epsilon$ about
$h_i(x_0)$ lie in $U_i$ and shrink $U_0$ around $x_0$ so that
each $h_i$ stays within $\epsilon$ of $h_i(x_0)$ there.
For the passage from fuzzy sets to compact sets, it suffices
to consider the cuts at level $1$.

Motivated by \cite{saavedra2025spaceability}, we extend the disjoint
recurrence condition by allowing continuous maps $h_1,\ldots,h_N$
to prescribe the targets of the iterates.

\begin{definition}
	Let $f_1,\ldots,f_N$ be continuous self-maps of a topological
	space $X$, and let $\mathcal{A}$ be a Furstenberg family. We
	denote by $d\text{-}\Sigma^{\mathrm{top}}(f_1,\ldots,f_N;\mathcal{A})$
	the set of tuples $(h_1,\ldots,h_N)$ of continuous self-maps
	of $X$ such that
	\[
	\left\{n\in\mathbb{N}:
	U_0\cap\bigcap_{i=1}^N f_i^{-n}(U_i)\ne\varnothing
	\right\}\in\mathcal{A}
	\]
	whenever $U_0,\ldots,U_N$ are open subsets of $X$ satisfying
	$U_0\cap\bigcap_{i=1}^N h_i^{-1}(U_i)\ne\varnothing$.
\end{definition}

\begin{proposition}\label{d-h-o}
	Let $N\geq 2$ and let $\mathcal{A}$ be a Furstenberg family.
	Let $f_1,\ldots,f_N$ and $h_1,\ldots,h_N$ be continuous self-maps
	of a metric space $X$. If
	\[
	(\hat{h}_1,\ldots,\hat{h}_N)\in
	d\text{-}\Sigma^{\mathrm{top}}(\hat{f}_1,\ldots,\hat{f}_N;\mathcal{A})
	\quad\text{on }\mathcal{F}_0(X),
	\]
	then
	\[
	(\overline{h}_1,\ldots,\overline{h}_N)\in
	d\text{-}\Sigma^{\mathrm{top}}
	(\overline{f}_1,\ldots,\overline{f}_N;\mathcal{A})
	\quad\text{on }\mathcal{K}(X).
	\]
\end{proposition}

\begin{proof}
	Every increasing homeomorphism of $[0,1]$ fixes $1$, so the
	definition of $d_0$ gives $d_H([u]_1,[v]_1)\leq d_0(u,v)$.
	In particular, the map $u\mapsto[u]_1$ is continuous on
	$\mathcal{F}_0(X)$.
	
	Let $Z_0,\ldots,Z_N$ be open subsets of $\mathcal{K}(X)$ and
	choose $K\in Z_0\cap\bigcap_{i=1}^N\overline{h}_i^{-1}(Z_i)$.
	For each $i$, the set $W_i=\{u\in\mathcal{F}(X):[u]_1\in Z_i\}$
	is open in $\mathcal{F}_0(X)$. The characteristic function
	$\chi_K$ belongs to $W_0$, and
	$[\hat{h}_i(\chi_K)]_1=\overline{h}_i(K)\in Z_i$, so
	$\hat{h}_i(\chi_K)\in W_i$ for every $i$. By the hypothesis,
	\[
	E:=\left\{n\in\mathbb{N}:
	W_0\cap\bigcap_{i=1}^N \hat{f}_i^{-n}(W_i)\ne\varnothing
	\right\}\in\mathcal{A}.
	\]
	For $n\in E$, take $\eta$ in the intersection defining $E$.
	Then $[\eta]_1\in Z_0$ and
	$\overline{f}_i^n([\eta]_1)=[\hat{f}_i^n(\eta)]_1\in Z_i$
	for every $i$. Thus the disjoint hitting-time set for
	$Z_0,\ldots,Z_N$ contains $E$ and belongs to $\mathcal{A}$.
\end{proof}

When the maps $h_i$ are homeomorphisms, membership in
$d\text{-}\Sigma^{\mathrm{top}}(f_1,\ldots,f_N;\mathcal{A})$
can be tested on a single nonempty open set $U$ and its images
$h_1(U),\ldots,h_N(U)$. To see the converse, given open sets
$U_0,\ldots,U_N$ with a common witness for the $h_i$, apply
this test to $U=U_0\cap\bigcap_{i=1}^N h_i^{-1}(U_i)$ and
use upward heredity. This formulation allows us to use the
commutativity argument from Theorem~\ref{prod-d}.

\begin{corollary}
	Let $N\geq 2$ and let $\mathcal{A}$ be a Furstenberg family.
	Let $f_1,\ldots,f_N$ be continuous self-maps and
	$h_1,\ldots,h_N$ homeomorphisms of a metric space $X$. Suppose
	that these $2N$ maps commute pairwise. The following statements
	are equivalent.
	\begin{enumerate}
		\item[(1)] For every $m\in\mathbb{N}$,
		\[
		(h_1^{(m)},\ldots,h_N^{(m)})\in
		d\text{-}\Sigma^{\mathrm{top}}
		(f_1^{(m)},\ldots,f_N^{(m)};\mathcal{A})
		\quad\text{on }X^m.
		\]
		\item[(2)] On $\mathcal{K}(X)$,
		\[
		(\overline{h}_1,\ldots,\overline{h}_N)\in
		d\text{-}\Sigma^{\mathrm{top}}
		(\overline{f}_1,\ldots,\overline{f}_N;\mathcal{A}).
		\]
		\item[(3)] On $\mathcal{F}_0(X)$,
		\[
		(\hat{h}_1,\ldots,\hat{h}_N)\in
		d\text{-}\Sigma^{\mathrm{top}}(\hat{f}_1,\ldots,\hat{f}_N;\mathcal{A}).
		\]
	\end{enumerate}
	Condition \textup{(3)} is also equivalent to the same membership
	on $\mathcal{F}_\infty(X)$.
\end{corollary}

\begin{proof}
	The hyperextension $\overline{h}_i$ is a homeomorphism with
	inverse induced by $h_i^{-1}$. For Vietoris neighbourhoods,
	\[
	\overline{h}_i\bigl(\mathcal{V}(U_1,\ldots,U_k)\bigr)
	=\mathcal{V}(h_i(U_1),\ldots,h_i(U_k)).
	\]
	This follows by applying $h_i$ and $h_i^{-1}$ to the containment
	and intersection conditions in the definition of $\mathcal{V}$.
	
	Assume \textup{(1)}. Fix $m\in\mathbb{N}$ and a basic rectangle
	$Z=\prod_{j=1}^m\mathcal{V}(U_{j,1},\ldots,U_{j,k_j})$
	in $\mathcal{K}(X)^m$. By \textup{(1)} on the rectangle
	$\prod_{j=1}^m\prod_{\ell=1}^{k_j}U_{j,\ell}$ in
	$X^{k_1+\cdots+k_m}$, the set
	\[
	\bigcap_{j=1}^m\bigcap_{\ell=1}^{k_j}
	\left\{n\in\mathbb{N}:
	U_{j,\ell}\cap\bigcap_{i=1}^N f_i^{-n}(h_i(U_{j,\ell}))
	\ne\varnothing
	\right\}
	\]
	belongs to $\mathcal{A}$. For each $n$ in this set, choose
	$x_{j,\ell}\in U_{j,\ell}$ with
	$f_i^n(x_{j,\ell})\in h_i(U_{j,\ell})$ for all $i$.
	Then $K_j=\{x_{j,1},\ldots,x_{j,k_j}\}$ belongs to the $j$th
	Vietoris neighbourhood defining $Z$, and $f_i^n(K_j)$ belongs
	to its image under $\overline{h}_i$. Hence the disjoint
	hitting-time set from $Z$ to the images
	$\overline{h}_i^{(m)}(Z)$ belongs to $\mathcal{A}$. By upward
	heredity, the same holds for every nonempty open subset of
	$\mathcal{K}(X)^m$ and its images. This proves \textup{(2)}
	by taking $m=1$, and establishes the corresponding membership
	on every $\mathcal{K}(X)^m$.
	
	We next show that \textup{(2)} implies \textup{(1)} by induction
	on $m$. For a nonempty open set $U\subseteq X$, apply
	\textup{(2)} to $\mathcal{V}(U)$ and its images
	$\mathcal{V}(h_i(U))$. If a compact set witnesses a hit at time
	$n$, then each of its points belongs to
	$U\cap\bigcap_{i=1}^N f_i^{-n}(h_i(U))$. This gives the result
	for $m=1$.
	
	Let $m\geq 2$ and assume the result for $m-1$. Fix a nonempty
	open rectangle $U_1\times\cdots\times U_m$ in $X^m$. Its
	disjoint hitting-time set to the images under $h_i^{(m)}$ is
	\[
	G:=\bigcap_{j=1}^m
	\left\{n\in\mathbb{N}:
	U_j\cap\bigcap_{i=1}^N f_i^{-n}(h_i(U_j))\ne\varnothing
	\right\}.
	\]
	For $Z=\mathcal{V}(U_1,\ldots,U_m)$, condition \textup{(2)}
	gives
	\[
	F:=\left\{n\in\mathbb{N}:
	Z\cap\bigcap_{i=1}^N\overline{f}_i^{-n}(\overline{h}_i(Z))
	\ne\varnothing
	\right\}\in\mathcal{A}.
	\]
	If $F\subseteq G$, upward heredity gives $G\in\mathcal{A}$.
	Otherwise, fix $n_0\in F\setminus G$ and choose $p$ such that
	$U_p\cap\bigcap_{i=1}^N f_i^{-n_0}(h_i(U_p))=\varnothing$.
	Take a compact set $K$ in the intersection defining $F$ at
	time $n_0$ and a point $x\in K\cap U_p$. For some $i_0$,
	the image $f_{i_0}^{n_0}(x)$ lies outside $h_{i_0}(U_p)$.
	Since $f_{i_0}^{n_0}(K)\subseteq\bigcup_{j=1}^m h_{i_0}(U_j)$,
	there is $q\ne p$ such that $f_{i_0}^{n_0}(x)\in h_{i_0}(U_q)$.
	It follows that
	\[
	V=U_p\cap f_{i_0}^{-n_0}(h_{i_0}(U_q))
	\]
	is a nonempty open set.
	
	Replace $U_p$ and $U_q$ by $V$. The induction hypothesis
	applied to the resulting rectangle with $m-1$ factors gives
	\[
	\begin{aligned}
		D:={}&\left\{n\in\mathbb{N}:
		V\cap\bigcap_{i=1}^N f_i^{-n}(h_i(V))\ne\varnothing
		\right\}\\
		&{}\cap\bigcap_{\substack{1\leq j\leq m\\j\notin\{p,q\}}}
		\left\{n\in\mathbb{N}:
		U_j\cap\bigcap_{i=1}^N f_i^{-n}(h_i(U_j))\ne\varnothing
		\right\}
		\in\mathcal{A}.
	\end{aligned}
	\]
	When $m=2$, the only factor is $V$. Fix $n\in D$ and choose
	$y\in V$ such that $f_i^n(y)\in h_i(V)$ for each $i$.
	Since $V\subseteq U_p$, the point $y$ witnesses the condition
	at $U_p$. Put $z=h_{i_0}^{-1}(f_{i_0}^{n_0}(y))\in U_q$.
	By commutativity,
	\[
	f_i^n(z)
	=h_{i_0}^{-1}\bigl(f_{i_0}^{n_0}(f_i^n(y))\bigr)
	\in h_i\bigl(h_{i_0}^{-1}(f_{i_0}^{n_0}(V))\bigr)
	\subseteq h_i(U_q)
	\qquad (1\leq i\leq N).
	\]
	Thus $z$ witnesses the condition at $U_q$ at the same time.
	For the other coordinates, the required witnesses exist by
	the definition of $D$.
	Hence $D\subseteq G$, and $G\in\mathcal{A}$. This completes
	the induction, since open rectangles form a basis and the
	hitting-time condition is preserved upon enlarging the source
	and its images.
	
	To pass from \textup{(1)} to the fuzzy hyperspace, let
	$W_0,\ldots,W_N$ be open subsets of $\mathcal{F}_\infty(X)$
	and choose $u\in W_0$ with $\hat{h}_i(u)\in W_i$ for every $i$.
	Choose $\epsilon>0$ so that $B_\infty(u,\epsilon)\subseteq W_0$
	and $B_\infty(\hat{h}_i(u),\epsilon)\subseteq W_i$ for each $i$.
	Use Lemma~\ref{parti} to choose a common partition
	$0=\alpha_0<\cdots<\alpha_L=1$ for $u,\hat{h}_1(u),\ldots,
	\hat{h}_N(u)$ at tolerance $\epsilon/3$, including the estimate
	at the $0$-cut. The tuple $([u]_{\alpha_1},\ldots,[u]_{\alpha_L})$
	belongs to $\prod_{\ell=1}^L B_H([u]_{\alpha_\ell},\epsilon/3)$.
	Its image under $\overline{h}_i^{(L)}$ belongs to
	$\prod_{\ell=1}^L B_H([\hat{h}_i(u)]_{\alpha_\ell},\epsilon/3)$
	by the cut identity in Proposition~\ref{propiedades}. The
	membership on $\mathcal{K}(X)^L$ proved above therefore gives
	a set in $\mathcal{A}$ of disjoint hitting times between these
	rectangles.
	
	At each such time $n$, choose compact sets $K_\ell$ with
	$d_H(K_\ell,[u]_{\alpha_\ell})<\epsilon/3$ and
	$d_H(\overline{f}_i^n(K_\ell),[\hat{h}_i(u)]_{\alpha_\ell})
	<\epsilon/3$ for all $i,\ell$. Form
	$\eta=\max_{1\leq\ell\leq L}(\alpha_\ell\chi_{K_\ell})$.
	As in Theorem~\ref{fuzzy-disjoint-transitivity}, the cuts of
	$\eta$ and $\hat{f}_i^n(\eta)$ at $\alpha_\ell$ are unions
	over $s\geq\ell$. The bound for finite unions gives
	\[
	\begin{aligned}
		d_H([\eta]_{\alpha_\ell},[u]_{\alpha_\ell})
		&<\frac{\epsilon}{3},\\
		d_H([\hat{f}_i^n(\eta)]_{\alpha_\ell},
		[\hat{h}_i(u)]_{\alpha_\ell})
		&<\frac{\epsilon}{3}.
	\end{aligned}
	\]
	On $(\alpha_{\ell-1},\alpha_\ell]$, comparison with the cut
	at $\alpha_\ell$ gives the bound $2\epsilon/3$ for both
	distances. At level zero, comparison with $\alpha_1$ gives
	the same bound. Taking the supremum yields
	$\eta\in B_\infty(u,\epsilon)\subseteq W_0$ and
	$\hat{f}_i^n(\eta)\in B_\infty(\hat{h}_i(u),\epsilon)
	\subseteq W_i$ for every $i$.
	Thus the disjoint hitting-time set for $W_0,\ldots,W_N$
	belongs to $\mathcal{A}$, proving the membership
	on $\mathcal{F}_\infty(X)$. It follows on $\mathcal{F}_0(X)$
	because the $d_0$ topology is coarser.
	Finally, Proposition~\ref{d-h-o} gives \textup{(3)}$\Rightarrow$
	\textup{(2)}.
\end{proof}

\begin{corollary}
	Let $N\geq 2$, let $\mathcal{A}$ be a Furstenberg family, and
	let $f_1,\ldots,f_N$ be pairwise commuting continuous self-maps
	of a metric space $X$. The following statements are equivalent.
	\begin{enumerate}
		\item[(1)] For every $m\in\mathbb{N}$, the maps
		$f_1^{(m)},\ldots,f_N^{(m)}$ are disjoint
		$\mathcal{A}$-topologically recurrent on $X^m$.
		\item[(2)] The maps $\overline{f}_1,\ldots,\overline{f}_N$
		are disjoint $\mathcal{A}$-topologically recurrent on
		$\mathcal{K}(X)$.
		\item[(3)] The maps $\hat{f}_1,\ldots,\hat{f}_N$ are disjoint
		$\mathcal{A}$-topologically recurrent on $\mathcal{F}_0(X)$.
		\item[(4)] The maps $\hat{f}_1,\ldots,\hat{f}_N$ are disjoint
		$\mathcal{A}$-topologically recurrent on $\mathcal{F}_\infty(X)$.
	\end{enumerate}
\end{corollary}

\begin{proof}
	Apply the preceding corollary with $h_1=\cdots=h_N=\mathrm{id}_X$.
	The Cartesian powers, hyperextension, and Zadeh extension of
	$\mathrm{id}_X$ are the identity maps on the corresponding spaces.
	With these targets, membership in $d\text{-}\Sigma^{\mathrm{top}}$
	is equivalent to disjoint $\mathcal{A}$-topological recurrence.
\end{proof}


\section{Uniformly positive entropy on hyperspaces}

The equivalence between $n$-UPE for a compact system and for its
hyperextension was established by Huang and Ye
\cite[Theorem~8.4]{huang2006local}. To extend the comparison to
the fuzzy hyperspaces, we first consider finite products. The
argument must give both a common set of times and a common
compact set of initial points for all itineraries.
As above, the fuzzy sets are normal, upper semicontinuous,
and compactly supported.

\begin{lemma}\label{upe-products}
	Let $n\geq 2$, let $X$ be a metric space with at least $n$
	points, and let $f\colon X\to X$ be continuous. If $f$ has
	$n$-UPE, then $f^{(m)}$ has $n$-UPE for every $m\geq 1$,
	where $X^m$ is endowed with the maximum metric.
	The itinerary condition in $X^m$ holds for any list of $n$
	targets, including repetitions.
\end{lemma}

\begin{proof}
	The itinerary condition also holds for a list of $n$ targets
	with repetitions. Indeed, complete the distinct points in the
	list to a set of $n$ distinct points and assign each entry of
	the original list the label of its representative. Every
	itinerary for the original list then gives an itinerary for the
	extended list, with the same compact set of initial points.
	
	To see that $f$ is weakly mixing, fix nonempty open sets $U,V$
	and choose a point in each as the first two targets, filling
	the list with repetitions if necessary. Apply the itinerary
	condition with a tolerance small enough that the balls about
	these two points are contained in $U$ and $V$, respectively.
	Choose two times $a<b$ from the resulting set of positive density.
	There is an
	orbit that visits $U$ at time $a$ and $V$ at time $b$, and an
	orbit that visits $V$ at both times. Thus
	$f^{b-a}(U)\cap V\ne\varnothing$ and
	$f^{b-a}(V)\cap V\ne\varnothing$. This is the weak mixing
	criterion in \cite[Theorem~1(b)]{banks2005chaos}.
	
	Now fix $\epsilon>0$ and targets
	$(x_{i,1},\ldots,x_{i,m})\in X^m$, $1\leq i\leq n$. We choose
	nonempty open sets $V_1,\ldots,V_n$ and nonnegative integers
	$r_1,\ldots,r_m$ such that
	\[
	f^{r_j}(V_i)\subseteq B(x_{i,j},\epsilon)
	\qquad (1\leq i\leq n,\ 1\leq j\leq m).
	\]
	Start with $r_1=0$ and $V_i=B(x_{i,1},\epsilon)$. At step $j$,
	weak mixing gives a common time $r_j$ for the transitions from
	$V_i$ to $B(x_{i,j},\epsilon)$ for all $i$ 
	\cite[Theorem~1(a)]{banks2005chaos}. Replace each $V_i$ by the
	nonempty intersection $V_i\cap f^{-r_j}(B(x_{i,j},\epsilon))$.
	These refinements preserve the inclusions from the earlier steps.
	
	Choose a point in each $V_i$ and a common tolerance for which the
	ball about each point lies in $V_i$. By $n$-UPE there are a set
	$\mathcal{A}\subseteq\mathbb{N}$ of positive density and a
	compact set $K\subseteq X$ such that each itinerary
	$\underline{s}\in\{1,\ldots,n\}^{\mathcal{A}}$ is realised by
	some $y_{\underline{s}}\in K$ with
	$f^a(y_{\underline{s}})\in V_{s(a)}$ for all $a\in\mathcal{A}$.
	It follows that
	\[
	f^a\bigl(f^{r_j}(y_{\underline{s}})\bigr)
	=f^{r_j}\bigl(f^a(y_{\underline{s}})\bigr)
	\in B(x_{s(a),j},\epsilon)
	\qquad (a\in\mathcal{A},\ 1\leq j\leq m).
	\]
	The tuples $(f^{r_1}(y_{\underline{s}}),\ldots,
	f^{r_m}(y_{\underline{s}}))$ all lie in the compact image of
	$K$ under $x\mapsto(f^{r_1}(x),\ldots,f^{r_m}(x))$. They
	therefore realise the required itineraries for $f^{(m)}$.
\end{proof}

\begin{theorem}\label{t.upe}
	Let $n\geq 2$, let $(X,d)$ be a metric space with at least $n$
	points, and let $f\colon X\to X$ be continuous. The following
	statements are equivalent.
	\begin{enumerate}
		\item[(1)] $f$ has $n$-UPE.
		\item[(2)] $\overline{f}$ has $n$-UPE on $\mathcal{K}(X)$.
		\item[(3)] $\hat{f}$ has $n$-UPE on $\mathcal{F}_\infty(X)$.
		\item[(4)] $\hat{f}$ has $n$-UPE on $\mathcal{F}_0(X)$.
	\end{enumerate}
\end{theorem}

\begin{proof}
	\textup{(1)}$\Rightarrow$\textup{(2)}.
	Fix $K_1,\ldots,K_n\in\mathcal{K}(X)$ and $\epsilon>0$.
	Approximate each $K_i$ by a finite subset of its points
	$x_{i,1},\ldots,x_{i,m}$ with
	\[
	d_H(K_i,\{x_{i,1},\ldots,x_{i,m}\})<\frac{\epsilon}{3}.
	\]
	We may take the same $m$ by repeating points in the shorter
	lists. By Lemma~\ref{upe-products}, there are a set
	$\mathcal{A}\subseteq\mathbb{N}$ of positive density and a
	compact set $C\subseteq X^m$ such that every itinerary
	$\underline{s}\in\{1,\ldots,n\}^{\mathcal{A}}$ has a witness
	$(y_1^{\underline{s}},\ldots,y_m^{\underline{s}})\in C$ with
	\[
	\max_{1\leq j\leq m}
	d\bigl(f^a(y_j^{\underline{s}}),x_{s(a),j}\bigr)
	<\frac{\epsilon}{3}
	\qquad (a\in\mathcal{A}).
	\]
	Put $K_{\underline{s}}=\{y_1^{\underline{s}},\ldots,
	y_m^{\underline{s}}\}$. For each $a\in\mathcal{A}$ the
	coordinate estimates give
	\[
	d_H\bigl(\overline{f}^a(K_{\underline{s}}),
	\{x_{s(a),1},\ldots,x_{s(a),m}\}\bigr)
	<\frac{\epsilon}{3}.
	\]
	By the triangle inequality,
	$d_H(\overline{f}^a(K_{\underline{s}}),K_{s(a)})<\epsilon$.
	The map $(y_1,\ldots,y_m)\mapsto\{y_1,\ldots,y_m\}$ is
	$1$-Lipschitz for the maximum and Hausdorff metrics, so its
	image of $C$ is a common compact set of witnesses.
	
	\medskip
	\noindent
	\textup{(2)}$\Rightarrow$\textup{(3)}.
	Fix $u_1,\ldots,u_n\in\mathcal{F}(X)$ and $\epsilon>0$.
	By Lemma~\ref{parti}, there is a common partition
	$0=\alpha_0<\alpha_1<\cdots<\alpha_N=1$ such that for every $k$,
	\[
	d_H([u_k]_\alpha,[u_k]_{\alpha_j})\leq\frac{\epsilon}{3}
	\qquad
	(\alpha\in(\alpha_{j-1},\alpha_j],\ 2\leq j\leq N).
	\]
	The bound at the $0$-cut gives the same estimate for
	$\alpha\in[0,\alpha_1]$ with $j=1$, since
	$[u_k]_{\alpha_1}\subseteq[u_k]_\alpha\subseteq[u_k]_0$.
	
	Apply Lemma~\ref{upe-products} to $\overline{f}$ and use the
	$n$ tuples $([u_k]_{\alpha_1},\ldots,[u_k]_{\alpha_N})$ as
	targets in $\mathcal{K}(X)^N$. There are a set
	$\mathcal{A}\subseteq\mathbb{N}$ of positive density and a
	compact set $C\subseteq\mathcal{K}(X)^N$ such that every
	itinerary $\underline{s}\in\{1,\ldots,n\}^{\mathcal{A}}$
	has a witness $(B_1^{\underline{s}},\ldots,B_N^{\underline{s}})\in C$
	satisfying
	\[
	d_H\bigl(\overline{f}^a(B_j^{\underline{s}}),
	[u_{s(a)}]_{\alpha_j}\bigr)<\frac{\epsilon}{3}
	\qquad (a\in\mathcal{A},\ 1\leq j\leq N).
	\]
	Set $u_{\underline{s}}
	=\max_{1\leq j\leq N}(\alpha_j\chi_{B_j^{\underline{s}}})$.
	This function is upper semicontinuous, has compact support,
	and attains $1$ on $B_N^{\underline{s}}$. Its cut at
	$\alpha\in(\alpha_{j-1},\alpha_j]$ is
	$\bigcup_{\ell=j}^N B_\ell^{\underline{s}}$. Its $0$-cut is the
	union of all the $B_\ell^{\underline{s}}$, so it coincides
	with the cut at $\alpha_1$.
	
	The Hausdorff distance between two finite unions of paired
	compact sets is at most the maximum of the distances between
	the paired sets. This holds because the distance from a point
	in one union to the other union is bounded by its distance
	to the corresponding member of the other union. Using the cut
	identity in Proposition~\ref{propiedades} and the nesting of the
	cuts of $u_{s(a)}$, we obtain
	\[
	\begin{aligned}
		d_H([\hat{f}^a(u_{\underline{s}})]_{\alpha_j},
		[u_{s(a)}]_{\alpha_j})
		&=d_H\left(
		\bigcup_{\ell=j}^N\overline{f}^a(B_\ell^{\underline{s}}),
		\bigcup_{\ell=j}^N[u_{s(a)}]_{\alpha_\ell}\right)\\
		&\leq\max_{j\leq\ell\leq N}
		d_H(\overline{f}^a(B_\ell^{\underline{s}}),
		[u_{s(a)}]_{\alpha_\ell})
		<\frac{\epsilon}{3}.
	\end{aligned}
	\]
	For $\alpha\in(\alpha_{j-1},\alpha_j]$, the cuts of
	$\hat{f}^a(u_{\underline{s}})$ at $\alpha$ and $\alpha_j$
	coincide. The triangle inequality through
	$[u_{s(a)}]_{\alpha_j}$ therefore gives
	\[
	d_H([\hat{f}^a(u_{\underline{s}})]_\alpha,
	[u_{s(a)}]_\alpha)\leq\frac{2\epsilon}{3}.
	\]
	On $[0,\alpha_1]$ the same estimate uses the cut at $\alpha_1$,
	including at $\alpha=0$. Taking the supremum over all levels
	yields $d_\infty(\hat{f}^a(u_{\underline{s}}),u_{s(a)})<\epsilon$
	for every $a\in\mathcal{A}$.
	
	For the fixed partition, the map
	$(B_1,\ldots,B_N)\mapsto\max_{1\leq j\leq N}(\alpha_j\chi_{B_j})$
	is $1$-Lipschitz from $\mathcal{K}(X)^N$ with the maximum
	metric to $\mathcal{F}_\infty(X)$. Indeed, at every level,
	including zero, the same bound for finite unions applies to
	the corresponding cuts. Thus the image of $C$ under this map
	is compact and contains every $u_{\underline{s}}$.
	
	\medskip
	\noindent
	\textup{(3)}$\Rightarrow$\textup{(4)}.
	Since $d_0\leq d_\infty$, the same witnesses satisfy the
	itinerary estimates for $d_0$. The identity from
	$\mathcal{F}_\infty(X)$ to $\mathcal{F}_0(X)$ is continuous,
	so the common compact set of witnesses is also compact for
	$d_0$.
	
	\medskip
	\noindent
	\textup{(4)}$\Rightarrow$\textup{(1)}.
	Fix distinct $x_1,\ldots,x_n\in X$ and $\epsilon>0$.
	Apply \textup{(4)} to $\chi_{\{x_1\}},\ldots,\chi_{\{x_n\}}$.
	There are a set $\mathcal{A}\subseteq\mathbb{N}$ of positive
	density and a compact set $C\subseteq\mathcal{F}_0(X)$ such
	that each itinerary has a witness $u_{\underline{s}}\in C$
	with
	\[
	d_0\bigl(\hat{f}^a(u_{\underline{s}}),
	\chi_{\{x_{s(a)}\}}\bigr)<\epsilon
	\qquad (a\in\mathcal{A}).
	\]
	Every increasing homeomorphism of $[0,1]$ fixes $1$, so the
	definition of $d_0$ gives $d_H([u]_1,[v]_1)\leq d_0(u,v)$.
	Together with Proposition~\ref{propiedades}, this gives
	\[
	d_H\bigl(f^a([u_{\underline{s}}]_1),\{x_{s(a)}\}\bigr)
	<\epsilon
	\qquad (a\in\mathcal{A}).
	\]
	Hence any $x_{\underline{s}}\in[u_{\underline{s}}]_1$
	satisfies $d(f^a(x_{\underline{s}}),x_{s(a)})<\epsilon$
	for every $a\in\mathcal{A}$.
	
	These points may all be chosen in the compact set
	$\bigcup_{u\in C}[u]_1$. Indeed, given a sequence of points in
	this union, choose for each point a fuzzy set in $C$ whose
	$1$-cut contains it. After passing to a subsequence, these
	fuzzy sets converge for $d_0$ to some $u\in C$. Their
	$1$-cuts converge in Hausdorff distance to $[u]_1$, so the
	distances of the chosen points to $[u]_1$ tend to zero.
	Choose points in $[u]_1$ whose distances to the corresponding
	points of the sequence tend to zero. A convergent subsequence
	of these points gives a subsequence of the original sequence
	converging in $[u]_1$. This gives the common compact set
	required for $n$-UPE of $f$.
\end{proof}

\begin{remark}The cardinality hypothesis reflects the use of $n$ distinct
targets in the definition. If $X$ has at most one point,
all four conditions hold vacuously. If $2\leq |X|<n$, the
condition for $f$ holds vacuously, but $\mathcal{F}(X)$ has
infinitely many elements. Indeed, one can fix membership
$1$ at one point and vary the membership at another.
The iterates of any map on a finite set are eventually
periodic, and $\hat{f}^a=\widehat{f^a}$ by
Proposition~\ref{propiedades}. A set of positive density
therefore contains distinct times $a,b$ with
$\hat{f}^a=\hat{f}^b$. An itinerary prescribing two disjoint
balls about distinct fuzzy targets at these times cannot be
realized. Thus \textup{(4)} fails in this case.
\end{remark}

\vspace{+0.4cm}

\hspace{-0.45cm}\textbf{Acknowledgments:} Alexander Arbieto was partially supported by CAPES– Finance Code 001, CNPq Grant 307877/2025-6, CNPq Projeto Universal, PRONEX-Dynamical Systems and FAPERJ “Programa Cientista do Nosso Estado", E-26/200.281/2026. Mayara
Braz was supported by CAPES 88887.015134/2024-00. Manuel Saavedra was supported by Fapesp Grant 2026/08439-1

\bibliographystyle{abbrv}
\bibliography{references}

\end{document}